\documentclass[leqno,oneside]{amsart}
\usepackage[left=2.7cm,right=2.7cm,bottom=3.2cm]{geometry}
\usepackage{indentfirst}
\usepackage[T1]{fontenc}
\usepackage{lmodern,microtype}
\usepackage{amsmath,amssymb,amsthm,bm}
\allowdisplaybreaks[2]
\usepackage{booktabs,cite}
\usepackage{xcolor}
\colorlet{source}{blue}
\colorlet{revision}{red}

\usepackage{tikz}
\usepackage[hidelinks]{hyperref}
\hypersetup{
  pdftitle={Rellich-type stability estimates and preasymptotic error analysis of linear edge element methods for Maxwell scattering with uniaxial PML truncation},
  pdfauthor={Yonglin Li and Yihan Wang}
}
\newtheorem{theorem}{Theorem}[section]
\newtheorem{lemma}[theorem]{Lemma}

\newtheorem{corollary}[theorem]{Corollary}

\newtheorem{remark}[theorem]{Remark}
\numberwithin{equation}{section}
\numberwithin{figure}{section}

\DeclareMathOperator{\curl}{curl}
\DeclareMathOperator{\diver}{div}
\DeclareMathOperator{\diag}{diag}
\newcommand{\Pigrad}{\Pi^{\nabla}}
\newcommand{\Picurl}{\Pi^{\operatorname{curl}}}
\newcommand{\diff}{\mathrm{d}}

\newcommand{\Rea}{\operatorname{Re}}
\newcommand{\Ima}{\operatorname{Im}}

\DeclareMathOperator{\supp}{supp}
\providecommand{\det}{\operatorname{det}}

\providecommand{\diag}{\operatorname{diag}}
\providecommand{\Span}{\operatorname{span}}
\providecommand{\Curl}{\operatorname{curl}} 
\providecommand{\Div}{\operatorname{div}} 
\providecommand{\det}{\operatorname{det}} 

\newcommand{\mi}{{\rm i}}

\newcommand{\ls}{\lesssim}

\definecolor{upmlblue}{RGB}{53,94,123}
\definecolor{upmlred}{RGB}{173,73,59}
\definecolor{upmlink}{RGB}{41,59,72}

\title[Stability and linear EEM for Maxwell equations with UPML]{
  Rellich-type stability estimates and preasymptotic error analysis of linear edge element methods for Maxwell scattering with uniaxial PML truncation
}

\author{Yonglin Li}
\address[Y. Li]{School of Mathematics and Statistics, Wuhan University, Wuhan 430072,
  People's Republic of China}
\email{yonglin.li@whu.edu.cn}

\author{Yihan Wang}
\address[Y. Wang]{School of Mathematics and Statistics, Wuhan University, Wuhan 430072,
  People's Republic of China}
\email{yihan\_wang@whu.edu.cn}

\date{}



\thanks{The authors were supported in part by the National Key R\&D Program of China
  (No. 2024YFA1012600), NSF of China (No. 12501562), and Hubei Provincial NSF (No. 2025AFB272).}

\begin{document}
  \begin{abstract}
    The time-harmonic Maxwell scattering problem with large wavenumber is truncated by the uniaxial perfectly matched layer (UPML) and then discretized by the linear N{\'e}d{\'e}lec edge element method (EEM) and continuous interior penalty edge element method (CIP-EEM). The well-posedness of the truncated UPML problem is proved for every positive wavenumber.
    By reducing the Maxwell PML system to three scalar Helmholtz-type PML equations with mixed boundary conditions, we develop a new Rellich multiplier approach to establish an optimal-order wavenumber-explicit stability estimate for the Maxwell PML solution. The PML absorbing functions are only required to be nonnegative, Lipschitz continuous, and strictly positive away from the physical domain. Neither monotonicity nor symmetry is required. By constructing a weighted operator based on the Helmholtz decomposition, using a superapproximation argument, and adding a suitable correction term to the Maxwell sesquilinear form, we establish a total error bound of \(C_1kh+C_2k^3h^2+C_3e^{-2k\tau}\) in the energy norm for both the EEM and CIP-EEM with divergence-free sources, provided that \(k^3h^2\) is sufficiently small. Here, \(k\) and \(h\) denote the wavenumber and mesh size, respectively, and \(\tau\) denotes the PML absorption. Numerical experiments are presented to illustrate the theoretical results and the effectiveness of CIP-EEM in reducing the pollution error.

  \end{abstract}
  \maketitle

  \section{Introduction}\label{sec:introduction}

  In this paper, we consider the radiation of time-harmonic
  electromagnetic waves 
  in a homogeneous medium. 
  With the time dependence \(e^{-\mathrm{i}\omega t}\), the electric field \(\bm E\) satisfies
  the Maxwell equations
  \begin{subequations}\label{eq:free}
    \begin{alignat}{2}
      \curl\curl\bm E-k^2\bm E&=\bm f
      &\qquad&\text{in }\mathbb R^3,\label{eq:free-field}\\
      \lim_{r\to\infty}r\big((\curl\bm E)\times\widehat x
      -\mathrm{i}k\bm E\big)&=0
      &\qquad&\text{uniformly in }\widehat x=x/r,\quad r=|x| .\label{eq:radiation}
    \end{alignat}
  \end{subequations}
  Here \(k>0\) is the wavenumber, \(\bm f\in L^2(\mathbb R^3)^3\) is a compactly supported
  source term, and \eqref{eq:radiation} is the Silver--M\"uller radiation condition.

  To solve \eqref{eq:free} by numerical discretization, the radiation condition
  \eqref{eq:radiation} at infinity needs to be approximated by a suitable artificial
  boundary condition. One such domain truncation technique is the perfectly matched
  layer (PML) method, which was first proposed by B\'erenger~\cite{berenger94} in 1994
  for the time-domain Maxwell equations. The PML method is designed to strongly
  attenuate outgoing waves without generating reflections back into the physical domain.
  It has therefore been widely applied to various wave equations, including
  the time-harmonic Maxwell equations \cite{bw05,bp07,blw10,bp12,ccz13,cz17} and the Helmholtz equation \cite{cl05,bp07,cz10,cx13}. Chew et al. ~\cite{cw94,cjm97} interpreted the PML method
  in terms of complex coordinate stretching. Depending on the choice of coordinate system,
  PML methods are commonly classified into radial PML and Cartesian PML. The former stretches
  the radial coordinate \(r\) into the complex plane, whereas the latter independently stretches
  each Cartesian coordinate \(x_j\). The Cartesian PML is also known as the uniaxial PML (UPML).
  When the PML is truncated at a suitable distance from the physical domain, the resulting
  truncation error decays exponentially as the PML parameter or the layer thickness increases;
  see, e.g.,~\cite{cl05,bw05,bp07,cw08,bp12,lw19,gls23a}.

  Wavenumber-explicit stability estimates play a key role in the preasymptotic error analysis
  of scattering problems with large wavenumber. The derivation of stability estimates
  for PML problems has long relied on technically involved arguments and delicate estimates.
  Two representative approaches are worth mentioning. The first relies on explicit
  representations of the PML solution and a careful asymptotic analysis of special functions;
  see, e.g., \cite{lw19,wz26,slw26,sw26}. The second employs techniques from semiclassical analysis to derive exterior resolvent estimates via nontrapping propagation and then transfer these estimates to the truncated problems; see, e.g., \cite{gls23a,ags26,oswz26}. 
  Both approaches have yielded stability estimates with optimal dependence on the wavenumber for PML solutions of scattering problems. In particular, the authors of \cite{oswz26} recently established the optimal-order stability estimate for the Maxwell-UPML problem under the assumption that the PML absorbing functions are of class $C^\infty$ and eventually constant.
  
  For scattering problems with impedance or Dirichlet-to-Neumann (DtN) boundary conditions, the classical
  Rellich multiplier method \cite{ml68,cf06,hetmaniuk07,cm08,hmp11,mswy18} provides a direct and elegant way to derive such stability estimates by testing the equation with the multiplier $x\cdot\nabla u$ or $x \times (\nabla\times \bm E)$ and integrating by parts. Extending this argument to PML problems, however, has long been a challenge. After complex coordinate stretching, the same multiplier produces terms of indefinite sign involving the spatially varying complex coefficients and their derivatives. 
  Chaumont-Frelet et al. \cite{cgn+22} made an important step in this direction by using a Rellich-type argument to establish an optimal-order stability estimate for the two-dimensional Helmholtz equation with radial PML truncation. Their analysis assumes a stretching factor of the form \(1+\mathrm{i}\sigma/k\), where \(\sigma\) is independent of \(k\). Thus, it excludes PML parameters that are independent of \(k\).
  More recently, Li, Wang, and You \cite{lwy26} derived a new Rellich–Morawetz identity
  for the Helmholtz equation with UPML truncation by replacing \(x\) in the multiplier
  \(x\cdot\nabla u\) with a suitably chosen smooth vector field \(X\). This identity yields a simpler and more direct proof of optimal-order stability under more general assumptions on the PML absorbing functions. Specifically, each absorbing function \(\sigma_j \in W^{1,\infty}(\mathbb{R})\) is assumed to be even, nondecreasing on \([0,\infty)\), zero for \(|t|\leq l_j\), and strictly positive for \(|t|>l_j\).

  One of the main contributions of this paper is that we extend the new Rellich multiplier approach developed in \cite{lwy26} to the time-harmonic Maxwell equations with UPML truncation. 
  Since the Maxwell solution need not belong to \(H^2(\Omega)^3\), and the perfectly conducting boundary condition prescribes only its tangential trace, the results in \cite{lwy26} cannot be applied directly. To overcome these difficulties, we work directly on the truncated domain by first reducing the Maxwell system to three scalar Helmholtz-type PML equations with mixed Dirichlet and Neumann
  boundary conditions and then extending the Rellich--Morawetz identity to these PML equations.
  Moreover, by carefully estimating
  the terms involving derivatives of the PML coefficients near the interfaces, we remove both the monotonicity and symmetry assumptions imposed in \cite{lwy26}. We only require that each absorbing function be Lipschitz continuous, vanish in the physical domain, and be strictly positive in the PML layer. 
  In this setting, we also establish the well-posedness of the truncated UPML problem for all $k>0$ and derive an exponentially small bound on the UPML truncation error in the physical domain for $k \ge 1$.

  {Wavenumber-explicit stability estimates allow us to quantify the pollution error at large wavenumbers. 
  Melenk and Sauter \cite{ms21,ms24} proved that the first-family \(hp\)-EEM is uniformly quasi-optimal in \(k\) for DtN and impedance boundary conditions, provided that \(kh/p\leq c_1\) and \(p\geq c_2\log k\), where \(h\) is the mesh size and \(p\) the polynomial degree. 
  For perfect electric conductor (PEC) boundary conditions, we refer to \cite{cfv22,cfe25} for asymptotic error analysis.
  For impedance problems, Lu, Wu, and Xu \cite{lwx19} derived preasymptotic estimates for the CIP-EEM with purely imaginary penalty parameters. Lu and Wu \cite{lw26} obtained an error bound of order \(kh+k^3h^2\) in the energy norm for both the linear EEM and CIP-EEM of second family under \(k^3h^2\leq C_0\). They also extended the EEM analysis to higher-order elements \cite{lw25a}.
  Shi et al. \cite{slw26} obtained analogous estimates for the spherical PML truncation with constant absorption in the layer. 
  For variable-coefficient PEC problems, Chaumont-Frelet, Galkowski, and Spence \cite[Theorem~1.3]{cgs26} derived preasymptotic error estimates for both families of N\'ed\'elec elements of arbitrary fixed order. Their bounds depend explicitly on the norm of the continuous solution operator and apply to a class of radial PML problems. They require the coefficients \(\mu^{-1}\) and \(\epsilon\) to have uniformly positive definite real parts. Even for linear elements, the boundary and interfaces must be \(C^2\), with \(\mu\) piecewise \(C^1\) and \(\epsilon\) piecewise \(C^{1,1}\); see \cite[Assumption~1.2 and (2.15)]{cgs26}.

  However, the boundary of our rectangular box is not \(C^2\), and Lipschitz continuous absorbing functions need not yield piecewise \(C^{1,1}\) coefficients. A further difficulty arises from the positivity requirement. To ensure that the PML tensors have uniformly positive definite real parts, several authors have used stretching factors of the form \(1+(s+\mi)\sigma\) with a suitably chosen \(s>0\); see, e.g. \cite{bp12,ccz13,cwx25}. In our setting, \(s=0\) and \(\mu=\epsilon=A\). The positivity condition in~\cite[(2.15)]{cgs26} requires the product of the maximum absorption strengths in any two coordinate directions to be less than one. For the three-dimensional Helmholtz equation with UPML truncation and \(s=0\), Li, Wang, and You~\cite{lwy26} overcame this difficulty by exploiting the rotated ellipticity of the principal coefficient matrix \(B^{-1}A\) of the normalized equation. They use a multiplier super-approximation argument to establish preasymptotic error estimates for high-order finite element methods in this setting. Extending this approach to the Maxwell variational formulation requires simultaneous control of \(A^{-1}\) in the curl term and \(A\) in the mass term.

  Our second main contribution is a preasymptotic error analysis of the Maxwell-UPML problem without any smallness assumption on the absorption strengths. We rotate \(A^{-1}\) and \(A\) in opposite directions by the pointwise median of the arguments of the three stretching factors. Both rotated matrices then have uniformly positive definite real parts. Combining these rotations with the Helmholtz decomposition and super-approximation for edge elements, we construct an elliptic projection and adapt the duality argument in \cite{lw26,lw25a}. For sufficiently large \(k\) and sufficiently small \(k^3h^2\), we obtain the preasymptotic error estimates in energy-norm and full \(L^2\)-norm for the EEM with both families of linear N\'ed\'elec elements. The estimates extend to the CIP-EEM under suitable conditions on the penalty parameters. For divergence-free sources, the energy-norm discretization error is bounded by \(C(kh+k^3h^2)\|\bm f\|_0\) for both methods.}

  The remainder of this paper is organized as follows. In Section~\ref{sec:model}, we introduce
  the UPML formulation for the Maxwell equations and state some of our main results.
  In Section~\ref{sc:section}, we establish the well-posedness and \(H^2\) regularity
  of the scalar UPML problems with mixed boundary conditions for all real \(k>0\),
  and derive a uniform stability estimate for \(k\ge1\) using a Rellich--Morawetz identity.
  In Section~\ref{mx:section}, we prove sharp wavenumber-explicit stability estimates
  for the Maxwell UPML problem and an exponential bound on the PML truncation in the physical domain. In Section~\ref{en:fe:section}, we establish stability and preasymptotic
  error estimates for both families of linear N{\'e}d{\'e}lec edge elements and extend the analysis to the CIP-EEM. Finally, numerical experiments are presented in Section~\ref{sec:numer} to validate the theoretical results.

  \section{PML method and main results}\label{sec:model}

  \subsection{Notation}

  For a domain \(G\subset\mathbb R^3\), the standard Sobolev spaces, such as $W^{m,p}(G)$,
  $H^m(G)$, and $L^2(G)$, together with notation for the corresponding norms and inner products,
  are adopted. We denote by \(H(\curl;G)\) the space of square-integrable vector
  fields with square-integrable distributional curl and by \(H_0(\curl;G)\) the closure
  of \(C_c^\infty(G)^3\) in its graph norm; see, e.g., \cite{af03,m03}. Moreover, we define
  the scalar and Maxwell energy norms on $G$ by
  \begin{equation}\label{eq:norms}
    \|v\|_{1,k,G}^2=\|\nabla v\|_{L^2(G)}^2+k^2\|v\|_{L^2(G)}^2,\qquad
    \|\bm v\|_{\mathrm{curl},k,G}^2=\|\curl\bm v\|_{L^2(G)}^2+k^2\|\bm v\|_{L^2(G)}^2.
  \end{equation}

  Let $C$ denote a generic positive constant that may vary with different occurrences but
  is independent of the wavenumber $k$ and the mesh size $h$. We also use the shorthand
  notation $A\lesssim B$ and $A\gtrsim B$ for the inequalities $A\leq CB$ and $A\geq CB$.
  $A\eqsim B$ means that $A\lesssim B$ and $A\gtrsim B$ hold simultaneously. For brevity,
  we denote by $\partial_j:=\partial_{x_j}$ the partial derivative with respect to $x_j$,
  and by $D^2$ the Hessian operator. We also write the summation simply as
  \begin{align*}
    \sum_j:=\sum_{j=1}^3, \quad \sum_{j,\ell}=\sum_{j=1}^3\sum_{\ell=1}^3.
  \end{align*}

  \subsection{The truncated PML problem}

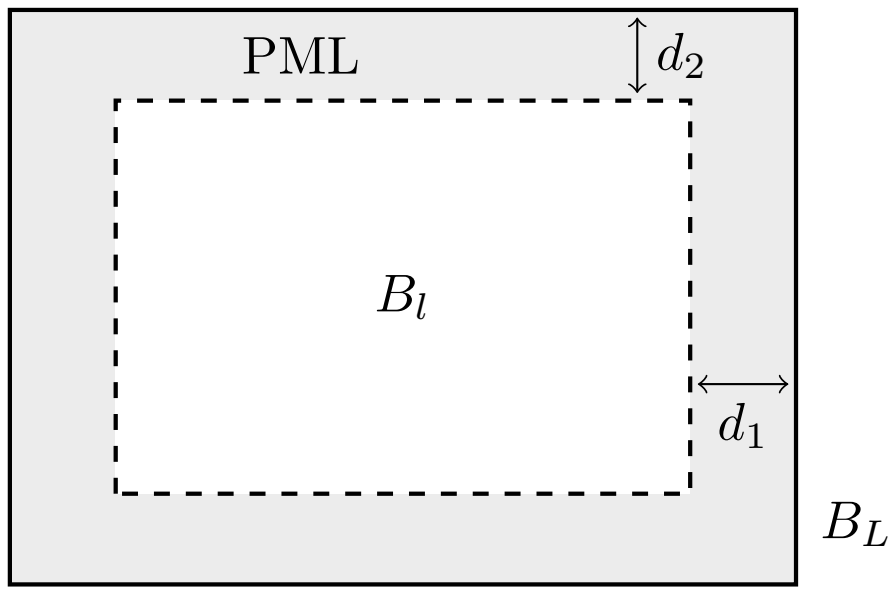
\begin{figure}[thbp]
    \centering
    \begin{tikzpicture}[scale=0.5]
      \def\Lx{5.2}
      \def\Ly{3.8}
      \def\lx{3.8}
      \def\ly{2.6}
      \fill[gray!15] (-\Lx,-\Ly) rectangle (\Lx,\Ly);
      \fill[white] (-\lx,-\ly) rectangle (\lx,\ly);
      \draw[thick] (-\Lx,-\Ly) rectangle (\Lx,\Ly);
      \draw[thick,dashed] (-\lx,-\ly) rectangle (\lx,\ly);
      \node at (0,0) {$B_l$};
      \node at (6,-3) {$B_L$};
      \node at (-1.35,3.2) {PML};
      \draw[<->] (\lx+0.1,-1.15) -- (\Lx-0.1,-1.15);
      \node[below] at ({(\lx+\Lx)/2},-1.15) {$d_1$};
      \draw[<->] (3.1,\ly+0.1) -- (3.1,\Ly-0.1);
      \node[right] at (3.1,{(\ly+\Ly)/2}) {$d_2$};
    \end{tikzpicture}
    \caption{Geometry of the UPML in the plane \(x_3=0\).}
    \label{fig:upml_geometry}
  \end{figure}

  The PML problem can be viewed as a complex coordinate stretching of the original
  scattering problem \eqref{eq:free}. Fix \(l_j,d_j>0\), and denote \(L_j=l_j+d_j\),
  where $d_j$ denotes the thickness of the PML in the $j$-th direction.
  Denote \(B_m=\prod_{j=1}^3(-m_j,m_j) \) and $I_j =(-L_j,L_j)$.
  We assume that $\supp {\bm f}\subset B_l$, where $B_l$ is called the physical domain. We denote by {$\Omega:=B_L$} the entire computational domain, by \(\Gamma_j\) the pair of open faces \(x_j=\pm L_j\), and by \(\nu\) the outward unit normal.
  Figure~\ref{fig:upml_geometry} shows the cross-section \(x_3=0\). For simplicity, we denote
  the inner products on $\Omega$ and $\partial\Omega$ by $(\cdot,\cdot):=(\cdot,\cdot)_\Omega$,
  $\langle\cdot,\cdot\rangle:=\langle\cdot,\cdot\rangle_{\partial\Omega}$, and write the
  norms on $\Omega$ by
  \begin{align*}
    |\cdot|_m := |\cdot|_{H^m(\Omega)}, \quad
    \|\cdot\|_{m} := \|\cdot\|_{H^m(\Omega)}, \quad
    \|\cdot\|_{1,k} := \|\cdot\|_{1,k,\Omega}, \quad
    \|\cdot\|_{\Curl,k}:= \|\cdot\|_{\Curl,k,\Omega}.
  \end{align*}

  We define $\alpha_j(t):=1+\mi\sigma_j(t)$, where $\sigma_j\in W^{1,\infty}(I_j)$
  is the PML absorbing function satisfying
  \begin{align}
    \sigma_j(t)=0 \;\; \text{for } |t|\leq l_j, \qquad
    {\sigma_j(t)>0 \;\;\text{for } l_j < |t| \leq L_j}.
    \label{eq:sigma}
  \end{align}
  {No monotonicity or symmetry condition is imposed on $\sigma_j$. By \eqref{eq:sigma}, the two absorption integrals 
  \begin{align}
    \tau_{j,\pm}:= \int_{l_j}^{L_j} \sigma_j(\pm t) \diff t > 0. \label{eq:tauj}
  \end{align}}
  The complex coordinate stretching is defined as
  \begin{align*}
    \tilde x_j := \int_0^{x_j} \alpha_j(t) \diff t \quad \text{and}
      \quad \tilde x = (\tilde x_1, \cdots, \tilde x_3).
  \end{align*}
  Then the Jacobian matrix $J:=\frac{\partial \tilde x}{\partial x}$ and coefficient
  $A$ are given by
  \begin{alignat}{1}\label{eq:stretch}
    J=\diag(\alpha_1,\alpha_2,\alpha_3),\qquad
    B=\det J=\prod_{j=1}^3\alpha_j,\qquad
    A=BJ^{-2}
    =\diag\!\left(\frac{B}{\alpha_1^2},\frac{B}{\alpha_2^2},\frac{B}{\alpha_3^2}\right).
  \end{alignat}
  We define the stretched PML solution by $\tilde{\bm E}(x) := J(x)^T\bm E(\tilde x(x))$.
  In $B_l$, $J=I$, so $\tilde E = E$. The chain rule yields
  $\Curl (J\bm v) = BJ^{-1}\Curl_{\tilde x} \bm v$ for smooth field $v$, from which we obtain
  the following PML equation
  \begin{align*}
    \curl(A^{-1} \curl \tilde{\bm E})-k^2A\tilde{\bm E} = 0
      \quad \text{in }\Omega\setminus\overline B_l,
  \end{align*}
  where $\tilde {\bm E}$ is expected to decay exponentially (see, e.g., \cite{bw05,bp12}). Hence,
  we could truncate the layer at \(\partial \Omega\) by imposing a perfectly conducting boundary
  condition there. Then we arrive at the truncated PML problem in the bounded domain $\Omega$:
  \begin{align}
    \curl(A^{-1} \curl \hat{\bm E})-k^2A\hat{\bm E} = \bm f \quad \text{in } \Omega; \qquad
    \nu \times\hat{\bm E} = 0 \quad \text{on } \partial \Omega. \label{eq:PML}
  \end{align}

  Next, we show that the principal coefficient matrix $A^{-1}$ is uniformly rotated elliptic. First, we let
  \[
    \sigma_0=\max_j\|\sigma_j\|_{L^\infty(I_j)}, \quad
    {\theta = \arctan \sigma_0 \in (0,{\pi}/{2}),\quad
      \theta_j=\arctan\sigma_j \in [0,\theta],}\quad
    \theta_*=\operatorname{med}\{\theta_1,\theta_2,\theta_3\}.
  \]
  The median is Lipschitz in its three arguments, hence
  $e^{\rm -i\theta_*}\in W^{1,\infty}(\Omega)$.
  Since $\arg A_{jj}=\sum_i\theta_i-2\theta_j$, we have
  $\arg e^{\rm -i \theta_*}A_{jj}
    = \min_i \theta_i + \max_i \theta_i - 2\theta_j$,
  whose absolute value is at most $\theta$, and then
  \begin{align*}
    \operatorname{Re}(e^{-\rm i\theta_*} A_{jj})
    &=\frac{|B|}{|\alpha_j|^2}
    \cos\bigg(\sum_{i}\theta_i-2\theta_j-\theta_*\bigg)
    \geq \frac{\cos\theta}{(1+\sigma_0^2)^{1/2}}
    =(1+\sigma_0^2)^{-1}.
  \end{align*}
  The same argument applies to $e^{\rm i \theta_*}A^{-1}_{jj}$. Consequently, we have
  the following uniformly rotated ellipticity estimates:
  \begin{equation}\label{eq:rotated-ellipticity}
    \operatorname{Re}(e^{- \rm i \theta_*} A\boldsymbol{\zeta}
    \cdot\overline{\boldsymbol{\zeta}})
    \geq (1+\sigma_0^2)^{-1}|\boldsymbol{\zeta}|^2,
    \quad
    \operatorname{Re}(e^{\rm i \theta_*} A^{-1} \boldsymbol{\zeta}
      \cdot\overline{\boldsymbol{\zeta}})
    \geq (1+\sigma_0^2)^{-3/2}|\boldsymbol{\zeta}|^2
      \quad \forall\,\boldsymbol{\zeta}\in\mathbb{C}^3.
  \end{equation}
  
  Finally, we define the sesquilinear form by
  $$
    a(\bm u,\bm v)
    =(A^{-1}\curl\bm u,\curl\bm v)-k^2(A\bm u,\bm v).
  $$
  Then the weak formulation of \eqref{eq:PML} is to find
  \(\hat{\bm E}\in H_0(\curl;\Omega)\) such that
  \begin{equation}\label{eq:weak}
    a(\hat{\bm E},\bm v)=(\bm f,\bm v)
    \quad\forall\bm v\in H_0(\curl;\Omega) .
  \end{equation}

  \subsection{Stability estimate}

  Now, we consider a general PML problem. Suppose $\bm g\in L^2(\Omega)^3$ and let $\bm u$ be
  the solution to the following PML equation:
  \begin{align}\label{eq:general}
    \curl(A^{-1} \curl \bm u)-k^2A\bm u = \bm g \quad \text{in } \Omega; \qquad
    \nu \times\bm u = 0 \quad \text{on } \partial \Omega,
  \end{align}
  Here we allow the source term $\bm g$ to be nonzero in the PML layer, as is required by the
  duality argument in the error analysis.
  The following two theorems give the stability estimates for the truncated PML problem.
  These are two of the main results of this paper and play a key role in the preasymptotic error
  analysis of EEM. For ease of exposition, we defer their proofs to Sections \ref{sec:pf1}--\ref{sec:pf2}.

  \begin{theorem}\label{thm:stability}
    For $k>0$, the problem \eqref{eq:general} has a unique solution. For \(k\ge1\),
    there exists a constant \(C_{\mathrm{stab}}>0\), depending only on the geometry of $\Omega$,
    the PML absorbing functions $\sigma_j$, and the layer thicknesses $d_j$, but independent
    of $k$ and $\bm g$, such that the solution $\bm u \in H_0(\operatorname{curl;\Omega})$
    to the PML problem \eqref{eq:general} satisfies
    \begin{equation}\label{eq:volstab}
      k\|\bm u\|_0+\|\curl\bm u\|_0
      \le C_{\mathrm{stab}}\|\bm g\|_0 .
    \end{equation}
  \end{theorem}

  Denote by \(H_0(\operatorname{curl;\Omega})^*\) the space of continuous antilinear functionals
  on \(H_0(\operatorname{curl;\Omega})\) with norm
  \[
    \|G\|_{*}
      =\sup_{\bm v\in H_0(\operatorname{curl;\Omega})\setminus\{0\}}
    \frac{|G(\bm v)|}{\|\bm v\|_{\mathrm{curl},k}} .
  \]

  \begin{theorem}\label{thm:infsup}
    For \(k\ge1\) and \(G\in H_0(\operatorname{curl;\Omega})^*\) the problem
    \(a(\bm u,\bm v)=G(\bm v)\) for every \(\bm v\in H_0(\operatorname{curl;\Omega})\)
    has a unique solution satisfying \(\|\bm u\|_{\mathrm{curl},k}
      \lesssim k\|G\|_{*}\). Moreover, the following inf-sup
    condition holds:
    \begin{equation}\label{eq:infsup}
      \beta_k:=
      \inf_{\bm w\in H_0(\operatorname{curl;\Omega})\setminus\{0\}}\
        \sup_{\bm v\in H_0(\operatorname{curl;\Omega})\setminus\{0\}}
      \frac{|a(\bm w,\bm v)|}
      {\|\bm w\|_{\mathrm{curl},k}\|\bm v\|_{\mathrm{curl},k}}
      \eqsim k^{-1}.
    \end{equation}
  \end{theorem}

  \subsection{Convergence analysis}
  {For each $j=1,2,3$, let }
  $S_{j}:=\min_{\pm}\int_{l_j}^{L_j}\sigma_j(\pm t)\,dt>0$ and
  \[
    \tau:=\min_{\substack{1\le j\le 3}}
    \frac{(L_j-l_j)S_{j}}
    {\bigl((L_j-l_j)^2+\sum_{i\ne j}(L_i+l_i)^2\bigr)^{1/2}} .
  \]
  For a source $\bm f$ supported in $B_l$, the following theorem establishes the convergence of the PML problem \eqref{eq:PML}. The proof is deferred to Section \ref{sec:pf3}.

  \begin{theorem}\label{mx:truncation}
    For every $k\ge1$, let $\bm E$ and $\hat{\bm E}$ solve the original problem \eqref{eq:free}
    and PML problem \eqref{eq:PML}, respectively. Then
    \begin{equation}\label{eq:maxwell-upml-truncation}
      \|\boldsymbol E-\hat{\boldsymbol E}\|_{\Curl,k,B_l}
      \le C e^{-2k\tau}\|\boldsymbol f\|_{0,B_l},
    \end{equation}
    where $C$ depends only on the geometry of $\Omega$ and the PML absorbing functions.
  \end{theorem}

  \section{Analyses of the scalar UPML problem with mixed boundary conditions}  \label{sc:section}

  {In this section, we analyze a class of scalar UPML equations with mixed boundary conditions.} For each \(j=1,2,3\), we impose the same homogeneous boundary condition on both faces of \(\Gamma_j\). Let \(\Gamma_D\) and \(\Gamma_N\) denote the unions of the open Dirichlet and Neumann faces, respectively, {with either but not both allowed to be empty}.  
  More precisely, we consider the following UPML equation for source $g\in L^2(\Omega)$:
  \begin{equation}\label{eq:scalar-upml}
      \begin{alignedat}{2}
          -\nabla\cdot(A\nabla z) - Bk^2 z &= g &\qquad &\text{in }\Omega, \\
          z&=0 & &\text{on }\Gamma_D, \\
          \nu \cdot A\nabla z &=0 & &\text{on }\Gamma_N.
      \end{alignedat}
  \end{equation}
  {On the boundary $\Gamma_N$, the Neumann condition reduces to $\partial_\nu z=0$ if $z\in H^2(\Omega)$.}
  Set
  \[
    V_D=\{v\in H^1(\Omega):v|_{\Gamma_D}=0\}.
  \]
  The weak formulation of \eqref{eq:scalar-upml} is to find $z\in V_D$ such that
  \begin{equation}\label{sc:weak}
    (A\nabla z,\nabla v)-k^2(Bz,v)=(g,v)
    \quad\forall v\in V_D.
  \end{equation}
  We also define the operator
  $\mathcal L_k^{\rm PML}:V_D\to V_D^*$ by
  \[
    \langle\mathcal L_k^{\rm PML}w,v\rangle
    =(A\nabla w,\nabla v)-k^2(Bw,v)
    \quad\forall\, w,v\in V_D.
  \]

  \subsection{Normalization, regularity, and well-posedness}

  We normalize the PML equation as follows:
  \begin{equation}\label{eq:normalized}
    -B^{-1}\nabla\cdot(A\nabla z)-k^2z = B^{-1}g.
  \end{equation}
  Denote
  \begin{align}
    a_j:=\alpha_j^{-2}=r_j-\mathrm{i}b_j,\qquad
    r_j=\frac{1-\sigma_j^2}{(1+\sigma_j^2)^2},\qquad
    b_j=\frac{2\sigma_j}{(1+\sigma_j^2)^2}. \label{ajrjbj}
  \end{align}
  Then $a_j\in W^{1,\infty}(\Omega)$ and $0\le b_j<1$. Denote
  $\mathcal P z:=-B^{-1}\nabla\cdot(A\nabla z)$. A direct calculation gives
  \[
    \mathcal Pz=-\sum_j\partial_j(a_j\partial_jz)+\frac12\sum_j a'_j\partial_jz .
  \]
  Moving the first-order term in $(\mathcal{P}-k^2)z=B^{-1}g$ to the right, we obtain the following equivalent equation 
  \begin{equation}\label{sc:normalized}
    -\sum_j \partial_j(a_j\partial_j z) - k^2 z = h, \qquad
    h:=B^{-1}g-\frac12\sum_j a'_j\partial_jz .
  \end{equation}

  \begin{lemma}\label{sc:regularity}
    For any fixed $k$, the operator $\mathcal{L}^{\rm PML}_k$ is Fredholm
    of index zero from $V_D$ to its antidual. If $z \in V_D$ is the solution
    to \eqref{sc:weak}, then $z \in H^2(\Omega)$.  
    Moreover,
    \begin{align}
      \|z\|_{2} \lesssim \|g\|_0+(1+k^2)\|z\|_0. \label{est:zH2}
    \end{align}
  \end{lemma}
  \begin{proof}
    As $\operatorname{arg}a_j \in [-2\theta,0]$, we obtain
    $\Rea (e^{\rm i\theta}a_j)\geq (1+\sigma_0^2)^{-3/2}>0$. Thus the rotated normalized equation satisfies G\aa rding's inequality. Using the compact embedding $V_D\hookrightarrow L^2(\Omega)$ and  McLean's theorem \cite[Theorem~2.34]{mclean00}, 
    we know that $\mathcal L_k^{\rm PML}$ is Fredholm of index zero.

    Following the reflection argument in \cite[proof of Lemma~5.8]{gr01}, we extend $z$
    and $h$ by odd reflection across $\Gamma_D$ and even reflection across $\Gamma_N$,
    and extend each $a_j$ evenly across all faces. Since the Jacobian of each coordinate
    reflection is a real diagonal matrix with entries $\pm1$, the same argument in \cite{gr01} applies
    to our complex diagonal coefficients. Successive reflections yield a periodic extension
    $z\in H^1_{\rm loc}(\mathbb R^3)$ with period cell $Q=\prod_j(-L_j,3L_j)$ satisfying the following equation in the weak sense:
    \[
      -\sum_j\partial_j(a_j\partial_j z)=k^2z+h
      \quad\text{in }\mathbb R^3.
    \]
    The extended coefficients remain Lipschitz continuous and satisfy the same rotated
    ellipticity bound. Hence McLean's interior regularity estimate \cite[Theorem~4.16,
    $r=0$]{mclean00} yields $z\in H^2_{\rm loc}(\mathbb R^3)$ and
    \[
      \begin{aligned}
        \|z\|_2
        &\lesssim \|k^2z+h\|_0+\|z\|_{1}\lesssim \|g\|_0+k^2\|z\|_0+\|z\|_{1} .
      \end{aligned}
    \]
    The Sobolev interpolation inequality yields the estimate \eqref{est:zH2} and completes the proof.
  \end{proof}

  \begin{theorem}\label{sc:wellposed}
    {Let $k >0$ or $k=0$ with $\Gamma_D\neq\varnothing$. Then $\mathcal L_k^{\rm PML}$ and its adjoint are isomorphisms from $V_D$ onto $V_D^*$. Moreover, for every $g\in L^2(\Omega)$, the unique solution $z$ to \eqref{sc:weak} belongs to $H^2(\Omega)$.}
  \end{theorem}
  \begin{proof}
    {By Lemma~\ref{sc:regularity}, $\mathcal L_k^{\rm PML}$ is Fredholm of index zero. It therefore suffices to prove that $\mathcal L_k^{\rm PML}$ is injective.}
    Recalling the definitions of $\tau_{j,\pm}$ in \eqref{eq:tauj}, we denote
    \[
      \tau_j=\tau_{j,+}+\tau_{j,-}>0,\qquad
      \ell_j=2L_j+\mathrm i\tau_j,\qquad
      t_j(x_j)=\ell_j^{-1}\int_{-L_j}^{x_j}\alpha_j(s)\,\diff s,
        \qquad D_j = \alpha_j^{-1} \partial_j.
    \]
    On a Dirichlet pair we take $\phi_{j,n}=\sin(n\pi t_j)$ for $n\ge1$, and on a Neumann pair we take
    $\phi_{j,n}=\cos(n\pi t_j)$ for $n\ge0$. 
    Since $t_j(-L_j)=0$, $t_j(L_j)=1$ and $D_jt_j=1/\ell_j$, the products $\Phi_{\bm n}=\prod_j\phi_{j,n_j} \in H^2(\Omega)$ satisfy the prescribed homogeneous boundary conditions and
    \[
      -B^{-1}\nabla\cdot(A\nabla \Phi_{\bm n}) = -\sum_jD_j^2\Phi_{\bm n}=\lambda_{\bm n}\Phi_{\bm n},\qquad
      \lambda_{\bm n}=\sum_j(n_j\pi/\ell_j)^2. 
    \]
    Since each $\tau_j > 0$, we have $\Ima \lambda_{\bm n} = -4\pi^2\sum_j n_j^2 L_j\tau_j/|\ell_j|^4<0$ for $\bm n \neq \bm 0$. The zero mode occurs only in the pure Neumann case, for which $\Phi_{\bm 0}=1$ and $\lambda_{\bm 0}=0$. Thus $\lambda_{\bm n} \neq k^2$ for every $\bm n$.

    {Next, we prove that $\{\Phi_{\bm n}\}$ is complete in $L^2(\Omega)$. 
    For fixed $j$, we denote $\varphi=\pi t_j(x_j)$ and $w=\cos\varphi$. 
    Since $\operatorname{Re}t'_j=(2L_j+\tau_j\sigma_j)/|\ell_j|^2>0$, $\operatorname{Re}t_j$
    increases strictly from zero to one. Thus $w$ is injective, since equality at two points gives $t_j(x)=2m\pm t_j(y)$ for some integer $m$, which forces $x=y$. 
    Its image $w({\overline I_j})$ is therefore a Jordan arc. By Walsh's polynomial approximation theorem on an arc \cite[Theorem~4]{schoenlein24}, the set $\{P\circ w : P \in \mathbb C[z]\}$ is dense in $C({\overline I_j})$ and hence in $L^2(I_j)$. The Chebyshev identities yield that 
    \begin{align*}
      \Span \{1,\cos\varphi,\dots,\cos(m\varphi)\} &= \Span \{1,w,\dots,w^m\}, \\
      \Span \{\sin\varphi,\dots, \sin(m\varphi)\} &= \sin\varphi \cdot \Span \{1,w,\dots,w^{m-1}\}.
    \end{align*}
    Since \(\sin\varphi\neq0\) almost everywhere on \(I_j\), the above identities imply that the cosine and sine systems are each complete in \(L^2(I_j)\). 
    Taking tensor products yields the completeness of \(\{\Phi_{\bm n}\}\) in \(L^2(\Omega)\).}
    

    Let $z$ solve the homogeneous problem. Taking $v=\overline \Phi_{\bm n}$ in \eqref{sc:weak} and integrating by parts, we obtain
    \[
      (\lambda_{\bm n}-k^2)(\Phi_{\bm n},\overline{Bz})=0 .
    \]
    Since \(\lambda_{\bm n}\neq k^2\), the completeness of \(\{\Phi_{\bm n}\}\) in \(L^2(\Omega)\) implies that \(Bz=0\) and hence \(z=0\). 
    {Consequently, $\mathcal L_k^{\rm PML}$ is an isomorphism from $V_D$ onto $V_D^*$, and so is its adjoint. The $H^2$ regularity for $g\in L^2(\Omega)$ follows from Lemma~\ref{sc:regularity}.} 
    This completes the proof.
  \end{proof}
  \begin{remark}
    The proof of Theorem~\ref{sc:wellposed} uses separation of variables in stretched coordinates (see~\cite{rv12,gt24} for the one-dimensional Dirichlet case). The authors in \cite{kd02} proved a similar completeness of the PML eigenmodes on the physical interval of a parallel-plate waveguide. Here we establish completeness on the entire computational domain $\Omega$, including the PML layers.
  \end{remark}

  \subsection{Stability estimates in the layer}

  For a fixed width $\rho \in (0,\min_j d_j)$, we define the interface strips and the corresponding integrals by
  \begin{equation}\label{sc:strips}
    {N_j:= \{x\in \Omega : l_j < |x_j| < l_j + \rho \},}
    \qquad N:=\bigg(\sum_j\int_{N_j}|\partial_jz|^2\,\diff x\bigg)^{1/2}.
  \end{equation}
  By continuity and \eqref{eq:sigma}, $\sigma_j$ has a positive minimum {on $[l_j+\rho,L_j]$}. Hence
  \begin{equation}\label{sc:ratio}
    M_\rho:=\max_j\operatorname*{ess\,sup}_{l_j+\rho \le |t| \le L_j}
    \frac{|a'_j(t)|^2}{b_j(t)}= \max_j\operatorname*{ess\,sup}_{l_j+\rho \le |t| \le L_j}
    \frac{2|\sigma'_j(t)|^2}{\sigma_j(t)(1+\sigma_j(t)^2)} < \infty.
  \end{equation}


  \begin{lemma}\label{sc:auxiliary}
    Let $h$ be defined by \eqref{sc:normalized} and $z \in V_D \cap H^2(\Omega)$ be the solution of \eqref{sc:weak}. For fixed $0 < \varepsilon \le 1$ and $k\geq \max \{\varepsilon^{-2}M_\rho,1\}$, we have
    \begin{equation}\label{sc:weighted}
      \begin{aligned}
        \max\bigg\{\|h\|_0,&\,
        \bigg(\sum_j\|a'_j\partial_jz\|_0^2\bigg)^{1/2},
        \,k^{1/2}\varepsilon
        \bigg(\sum_j\int_{\Omega} b_j|\partial_jz|^2\,\diff x\bigg)^{1/2},\\
        &\ k^{-1/2}\varepsilon
        \bigg(\sum_{j,\ell}\int_{\Omega} b_j|\partial_{j\ell}z|^2\,\diff x\bigg)^{1/2}
        \bigg\}
        \le c_{\rm aux}\big(\|g\|_0+N+\varepsilon^2\|z\|_{1,k}\big),
      \end{aligned}
    \end{equation}
    where $c_{\rm aux} \ge 1$ is a constant  independent of $k$, $\rho$ and $\varepsilon$.
  \end{lemma}
  \begin{proof}
    First, testing \eqref{sc:normalized} by $z$ and taking the imaginary part gives
    \begin{equation}\label{eq:D_1}
      \sum_j\int_{\Omega} b_j|\partial_jz|^2\,\diff x
      =-\operatorname{Im}(h,z)\le k^{-1}\|h\|_0\|z\|_{1,k}.
    \end{equation}

    {Noting $a'_j=0$ for $|x_j| < l_j$} and using \eqref{sc:ratio}, we obtain
    \begin{equation}\label{est:dadz}
      \begin{aligned}
        \int_\Omega|a'_j\partial_j z|^2 \diff x &= \int_{N_j} |a_j'\partial_jz|^2 \diff x
          + \int_{\Omega \setminus N_j} |a_j'\partial_jz|^2 \diff x
          \leq \|a'_j\|^2_{L^\infty(I_j)} N^2 + {M_{\rho}} \int_\Omega b_j|\partial_j z|^2 \diff x.
      \end{aligned}
    \end{equation}
    Then, using the definition of $h$ and \eqref{eq:D_1}--\eqref{est:dadz}, we obtain
    \begin{align*}
      \|h\|_0^2 \ls \|g\|_0^2 + \sum_j \|a'_j\partial_j z\|_0^2
        \ls \|g\|_0^2 + N^2 + M_{\rho} k^{-1} \|h\|_0 \|z\|_{1,k},
    \end{align*}
    which, by Young's inequality and the condition ${M_{\rho}}/{k}\leq \varepsilon^2$,
    gives the first estimate in \eqref{sc:weighted}:
    \begin{align}
      \|h\|_0 \ls \|g\|_0 + N + \varepsilon^2 \|z\|_{1,k}. \label{est:h}
    \end{align}
    Moreover, from \eqref{eq:D_1} and \eqref{est:h}, we get
    \begin{align*}
      \sum_j\int_{\Omega} b_j|\partial_jz|^2 \diff x
        \ls k^{-1}\|z\|_{1,k} (\|g\|_0 + N + \varepsilon^2\|z\|_{1,k})
        \ls k^{-1}(\varepsilon^2\|z\|_{1,k}^2 + \varepsilon^{-2}\|g\|_0^2 + \varepsilon^{-2} N^2),
    \end{align*}
    which is the third estimate in \eqref{sc:weighted}. Then the second estimate in
    \eqref{sc:weighted} follows from \eqref{est:dadz}.

    It remains to prove the last estimate in \eqref{sc:weighted}. {Testing \eqref{sc:normalized} with $-\Delta z$, integrating by parts twice, and using the homogeneous boundary conditions and $\partial_\ell a_j=0$ for $j\neq \ell$, we obtain}
    \begin{equation}\label{sc:hessianid}
      (h,-\Delta z)=\sum_{j,\ell}\int_{\Omega}a_j|\partial_{j\ell}z|^2\,\diff x
      +\sum_j\int_{\Omega}a'_j(\partial_jz)(\partial_{jj}\bar z)\,\diff x
      -k^2\|\nabla z\|_0^2.
    \end{equation}
    {Here the integrations by parts are justified by the $H^2(\Omega)$-density of smooth functions satisfying the same homogeneous boundary conditions.}
    Taking the imaginary part of \eqref{sc:hessianid} yields
    \[
      \sum_{j,\ell}\int_{\Omega} b_j|\partial_{j\ell}z|^2\,\diff x
      =-\operatorname{Im}(h,-\Delta z)
      +\operatorname{Im}\sum_j\int_{\Omega} a'_j(\partial_jz)(\partial_{jj}\bar z)\,\diff x .
    \]
    Using Lemma~\ref{sc:regularity}, Cauchy--Schwarz inequality and the first two estimates
    in \eqref{sc:weighted}, we obtain
    \begin{align*}
      \sum_{j,\ell}\int_{\Omega} b_j|\partial_{j\ell}z|^2 \diff x
        &\ls \|h\|_0\|\Delta z\|_0 + \Big(\sum_j\|a_j'\partial_jz\|_0^2 \Big)^{1/2} \|D^2z\|_0 \\
      &\ls (\|g\|_0 + N + \varepsilon^2 \|z\|_{1,k})(k\|z\|_{1,k}+\|g\|_0)\\
      & \ls k(\varepsilon^{-2}\|g\|_0^2 + \varepsilon^{-2}N^2 + \varepsilon^2\|z\|_{1,k}^2).
    \end{align*}
    This completes the proof.
  \end{proof}

  \begin{remark} 
    Since $\sigma_j = 0$ in $B_l$, the $b_j$-weighted estimates in \eqref{sc:weighted} are restricted to the PML layer. 
    We therefore expect the stability estimate away from the PML interface to improve the dependence on \(k\) by half an order compared with the global estimate.
    This improvement helps establish an optimal-order stability estimate in $k$ using the Rellich identity in the following subsections.
  \end{remark}

  \subsection{Rellich--Morawetz identity}

  We first construct a smooth vector field $X(x)$ for the normalized PML equation. {This function will replace \(x\) in the classical Rellich multiplier \(x\cdot\nabla u\).}

  \begin{lemma}\label{sc:multiplier}
    For fixed $P\ge1$, there exist a smooth real function $X(x) = (X_1(x_1),\cdots,X_3(x_3))$ such that for each $j$,
    $X_j(\pm L_j)= {X''_j(\pm L_j) = 0}$. Moreover, there exists
    a constant $c_0 \geq 0$ such that 
    \begin{equation}\label{sc:gain}
      \|X\|_{L^\infty(\Omega)}\le R:=\Bigl(\sum\nolimits_j({L_j}+1)^2\Bigr)^{1/2},\qquad
      p_j:=(2X'_j-1)r_j-X_jr'_j\ge\frac12+P{\bf1}_{N_j}-c_0 b_j,
    \end{equation}
    where $r_j$, $b_j$ and $N_j$ are defined in \eqref{ajrjbj} and \eqref{sc:strips}, respectively.
  \end{lemma}
  \begin{proof}
    {Choose sufficiently small $\rho>0$ such that $4P\rho\leq1$, $2\rho<\min_j\{l_j,d_j/2\}$, and
    \[
      r_j(t)\geq 3/4,\quad
      3(L_j+1)\|\sigma_j'\|_{L^\infty(I_j)} b_j(t)\leq 1/4
      \quad\text{for }|t|\leq l_j+2\rho.
    \]
    This is possible by continuity since $r_j=1$ and $b_j=0$ on $[-l_j,l_j]$.
    Following \cite[Lemma~3.6]{lwy26}, choose smooth cutoffs $0\leq\psi_j,\chi_j\leq1$ on ${\overline{I}_j}$ such that
    \begin{alignat*}{2}
      \psi_j(t)&=1 \quad\text{if }\bigl||t|-l_j\bigr|\leq\rho,
      &\qquad \psi_j(t)&=0 \quad\text{if }\bigl||t|-l_j\bigr|\geq2\rho,\\
      \chi_j(t)&=1 \quad\text{if }|t|\leq l_j+d_j/2,
      &\qquad \chi_j(t)&=0 \quad\text{if }|t|\geq l_j+3d_j/4.
    \end{alignat*}
    Then we define
    \[
      X_j(t):=\chi_j(t)\left(t+P\int_0^t\psi_j(s)\,\diff s\right).
    \]
    It is obvious that $X_j(\pm L_j)= {X''_j(\pm L_j) = 0}$ and $|X_j(t)|\leq L_j+4P\rho\leq L_j+1$, hence $\|X\|_{L^\infty(\Omega)} \le R$.

    It remains to prove the second estimate in \eqref{sc:gain}. For $|t|\leq l_j$, we have $p_j=2X_j'-1=1+2P\psi_j\geq1$.
    On $l_j<|t|<l_j+\rho$, we have $X_j'=1+P$.
    By \eqref{ajrjbj} and the choice of $\rho$, it holds that
    \[
      r_j'=b_j\sigma_j'\frac{\sigma_j^2-3}{1+\sigma_j^2},\qquad
      |X_jr_j'|\leq3(L_j+1)\|\sigma_j'\|_{L^\infty(I_j)} b_j\leq\frac14,
    \]
    where we have used $|\sigma_j^2-3|\leq\sigma_j^2+3$. 
    Hence $p_j\geq\tfrac34(1+2P)-\tfrac14\geq\tfrac12+P$ on $N_j$.
    Finally, $b_j$ has a positive minimum on $l_j+\rho\leq|t|\leq L_j$ by
    \eqref{eq:sigma}. Since $p_j\in L^\infty(I_j)$, the choice
    \begin{equation}\label{eq:c}
      c_0:=\max_j\operatorname*{ess\,sup}_{l_j+\rho\leq|t|\leq L_j}
      \frac{(1/2-p_j(t))_+}{b_j(t)}<\infty,
    \end{equation}
    which gives $p_j\geq\tfrac12-c_0b_j$ there. This completes the proof.}
  \end{proof}

  \begin{remark}
    The strip width $\rho$ depends on $P$ but is independent of $k$. Note that \eqref{sc:gain} gives
    \[
      \sum_j\int_\Omega p_j|\partial_j z|^2\,\diff x
      \geq \frac12\|\nabla z\|_0^2 + PN^2
      - c_0\sum_j\int_\Omega b_j|\partial_j z|^2\,\diff x.
    \]
    The first term on the right controls the gradient throughout $\Omega$.
    For sufficiently large $P$, the additional energy $PN^2$ on the interface strips absorbs the $N^2$ terms arising from the estimates in Lemma~\ref{sc:auxiliary}.
    The last term allows $p_j$ to be negative, which is controlled by the weighted gradient estimate in \eqref{sc:weighted}. 
  \end{remark}
  Next, denote
  \begin{equation}\label{eq:def-q}
    q:=\frac{\nabla\cdot X-1}{2},\qquad Mz:=X\cdot\nabla z+qz.
  \end{equation}

  {The following lemma extends the Rellich--Morawetz identity in \cite[Lemma~3.8]{lwy26} from homogeneous Dirichlet boundary conditions to mixed Dirichlet--Neumann boundary conditions.
  We use this identity to establish the stability estimate for the mixed problem \eqref{sc:weak}. 
  Although the proof is similar to that in \cite{lwy26}, we present it in full here for completeness.}

  \begin{lemma}[Rellich--Morawetz identity]\label{sc:rellich-lemma}
    Let $X$ be constructed in Lemma~\ref{sc:multiplier}, and let $q,M$ be defined by
    \eqref{eq:def-q}. Suppose $z\in H^2(\Omega)\cap{V_D}$ is the solution to \eqref{sc:weak}, then
    \begin{align}\label{sc:rellich}
      2\operatorname{Re}(h,Mz)
      ={}&\sum_j\int_{\Omega} p_j|\partial_jz|^2\,\diff x+k^2\|z\|_0^2
      -\int_{\Omega}\Big(\sum_j\partial_j(r_j\partial_jq)\Big)|z|^2\,\diff x \notag\\
      &+2\operatorname{Im}\sum_{j,\ell}\int_{\Omega} b_jX_\ell(\partial_jz)
      (\partial_{j\ell}\bar z)\,\diff x
        +2\operatorname{Im}\sum_j\int_{\Omega} b_j(\partial_jq)(\partial_jz)\bar z\,\diff x .
    \end{align}
  \end{lemma}
  \begin{proof}
    Testing \eqref{sc:normalized} by $2Mz$ and taking the real part, we obtain
    \begin{equation}\label{eq:testMz}
      -2\operatorname{Re}\sum_j(\partial_j(a_j\partial_jz),Mz)
      -2\operatorname{Re}(k^2z,Mz)=2\operatorname{Re}(h,Mz).
    \end{equation}
    Integrating by parts, the first term of the equality above becomes
    \begin{align*}
      -2\operatorname{Re}\sum_j(\partial_j(a_j\partial_jz),Mz)
      &=2\operatorname{Re}\sum_j(a_j\partial_jz,\partial_j(Mz))-2\operatorname{Re}\int_{\partial \Omega}
      \Big(\sum_j a_j(\partial_jz)\nu_j\Big)\overline{Mz}\,\diff s\\
      &=:S_1+S_2 .
    \end{align*}
    First, on $\Gamma_D$, we have $z=0$ and $\nabla z=\nu\partial_\nu z$. As
    $X(x)\cdot\nu=\pm X_j(\pm L_j)=0$ on $\partial \Omega$, it follows that $Mz=0$ on $\Gamma_D$.
    On a Neumann face $x_m=\pm L_m$, the flux $\sum_j a_j(\partial_jz)\nu_j=a_m\partial_\nu z$
    vanishes. Thus $S_2=0$.

    Noting $\partial_j(Mz)=X\cdot\nabla(\partial_j z)+(X'_j+q)\partial_jz+(\partial_jq)z$, we have
    \begin{align*}
      S_1={}&2\operatorname{Re}\sum_j\int_{\Omega} a_j\partial_jz
      \big(X\cdot\nabla(\partial_j\bar z)+(\partial_jq)\bar z\big)\,\diff x
        +\sum_j\int_{\Omega} 2(X'_j+q)r_j|\partial_jz|^2\,\diff x .
    \end{align*}
    Integrating by parts again, we get
    \begin{align*}
      \int_\Omega a_j \partial_j z(X \cdot \nabla(\partial_j \overline z)) \diff x
      &= -\int_\Omega \nabla \cdot (a_j (\partial_j z) X) (\partial_j \overline z) \diff x \\
      &= -\int_\Omega (\nabla \cdot X)a_j |\partial_j z|^2 \diff x - \int_\Omega (X_ja'_j
        \partial_j z + a_j X \cdot \nabla(\partial_j z)) \partial_j \overline z \diff x ,
    \end{align*}
    which leads to
    \begin{equation*}
      \begin{aligned}
        &~2\Rea \int_\Omega a_j \partial_j z(X \cdot \nabla(\partial_j \overline z)) \diff x \\
        =&~ \int_\Omega (\overline a_j - a_j) \partial_j \overline z (X \cdot
          \nabla(\partial_j z)) \diff x -\int_\Omega (\nabla \cdot X)a_j |\partial_j z|^2 \diff x
          -\int_\Omega X_ja'_j |\partial_j z|^2 \diff x \\
        =&~ 2 \Ima \sum_\ell \int_\Omega b_j X_\ell\partial_j z \partial_{j\ell}\overline z \diff x
          - \int_\Omega (\nabla \cdot X) r_j |\partial_j z|^2 \diff x
          - \int_\Omega X_j r'_j |\partial_j z|^2 \diff x.
      \end{aligned}
    \end{equation*}
    Similarly, we have
    \begin{align*}
      2\operatorname{Re}\sum_j\int_{\Omega} a_j\partial_jz(\partial_jq)\bar z\,\diff x
      =&-\int_{\Omega}\Big(\sum_j\partial_j(r_j\partial_jq)\Big)|z|^2\,\diff x
        +2\operatorname{Im}\sum_j\int_{\Omega} b_j(\partial_jq)(\partial_j z)\bar z\,\diff x .
    \end{align*}
    Also, on a face $F$ given by $x_m=\pm L_m$, the boundary term in this last integration by
    parts is $\int_F r_m(\partial_\nu q)|z|^2\,\diff s$. It vanishes on $\Gamma_D$ since $z=0$,
    and on $\Gamma_N$ since $\partial_\nu q=\pm X_m''/2=0$ by Lemma~\ref{sc:multiplier}.
    Combining $S_2 = 0$, we obtain
    \begin{equation}\label{eq:d2zMz}
      \begin{aligned}
        &\,-2\Rea \sum_j (\partial_j(a_j\partial_jz),Mz) \\
        =&\, \sum_j \int_\Omega p_j|\partial_j z|^2 \diff x
          -\int_{\Omega} \Big(\sum_j \partial_j(r_j\partial_j q)\Big)|z|^2 \diff x \\
        &\,\qquad +2 \Ima \sum_{j,\ell}
          \int_{\Omega} b_j X_\ell\partial_j z \partial_{j\ell}\bar{z}\diff x
          + 2\Ima \sum_j \int_{\Omega} b_j(\partial_j q) (\partial_j z) \overline{z}\diff x.
      \end{aligned}
    \end{equation}
    Finally, using $2\operatorname{Re}(z X\cdot\nabla\bar z)=X\cdot\nabla|z|^2$ and noting
    that the boundary term $-k^2\int_{\partial \Omega}(X\cdot\nu)|z|^2\,\diff s$ also vanishes
    on the Neumann faces since $X\cdot\nu=0$ and $q = \frac{1}{2}(\nabla \cdot X-1)$, we get
    \begin{equation}\label{eq:Mz}
      -2\operatorname{Re}(k^2z,Mz)
      =k^2\int_{\Omega}(\nabla\cdot X-2q)|z|^2\,\diff x=k^2\|z\|_0^2 .
    \end{equation}
    Then \eqref{sc:rellich} follows by inserting
    \eqref{eq:d2zMz} and \eqref{eq:Mz} into \eqref{eq:testMz}. This completes the
    proof.
  \end{proof}

  \subsection{Wavenumber-explicit stability estimate} 
  The following theorem shows that the stability estimate for the PML problem with mixed boundary conditions has the same optimal dependence on the wavenumber as that established in \cite[Theorem 2.3]{lwy26} for the pure Dirichlet case.
  \begin{theorem}\label{sc:theorem}
    For every $k\ge1$ and $g\in L^2(\Omega)$, there exists a constant $C_{\rm stab} >0$,
    depending only on the geometry of $\Omega$, the PML absorbing functions $\sigma_j$,
    and the layer thickness $d_j$, but independent of $k$, such that the solution
    $z \in H^2(\Omega)\cap V_D$ of \eqref{sc:weak} satisfies
    \begin{equation}\label{sc:stability}
      \|z\|_{1,k}+k^{-1}\|D^2z\|_0\le C_{\rm stab}\|g\|_0 .
    \end{equation}
  \end{theorem}

  \begin{proof}
    Lemma~\ref{sc:rellich-lemma} shows that all boundary terms vanish
    for the mixed problem. Using \eqref{sc:weighted} and \eqref{sc:gain} to estimate
    the volume terms in \eqref{sc:rellich} as in
    \cite[Section~3.4, proof of Theorem~2.3]{lwy26}, we obtain
    \[
      \tfrac12\|z\|_{1,k}^2+PN^2
      \leq C\varepsilon^{-2}\bigl(\|g\|_0^2+N^2\bigr)
      +\bigl(C\varepsilon^2+\tfrac18\bigr)\|z\|_{1,k}^2
    \]
    for all sufficiently large $k$. Here $C$ depends only on $R$ and $c_{\rm aux}$,
    both independent of $P$, $\rho$ and $\varepsilon$. Choose $0<\varepsilon\leq1$
    so that $C\varepsilon^2\leq1/8$, then $P\geq1$ so that $C\varepsilon^{-2}\leq P/2$.
    With $\rho$, $X$ and $c_0$ now fixed by Lemma~\ref{sc:multiplier}, we can take
    $k_0\geq\max\{1,\varepsilon^{-2}M_\rho\}$ large enough for the above inequality
    to hold for all $k\geq k_0$. Absorbing the terms involving $N^2$ and
    $\|z\|_{1,k}^2$ gives $\|z\|_{1,k}\lesssim\|g\|_0$.

    {By Theorem~\ref{sc:wellposed}, $\mathcal L_k^{\rm PML}:V_D\to V_D^*$ is invertible for each $k\in[1,k_0]$.}
    Since $\mathcal L_k^{\rm PML}$ depends continuously on $k$ in operator norm,
    the compactness argument in \cite[Section~3.4]{lwy26} gives a uniform
    bound on its inverse over $[1,k_0]$. Thus $\|z\|_{1,k}\lesssim\|z\|_1\lesssim\|g\|_0$ on this interval.
    Finally, \eqref{est:zH2} and $k\|z\|_0\leq\|z\|_{1,k}$ yield
    \eqref{sc:stability} for all $k\geq1$. 
    This completes the proof.
  \end{proof}

  \section{Proofs of Theorems \ref{thm:stability} and \ref{thm:infsup} and \ref{mx:truncation}}
  \label{mx:section}

  In this section, we reduce the stability analysis of the Maxwell UPML problem \eqref{eq:general} to estimates for three auxiliary scalar equations \eqref{eq:scalar-upml}. The desired stability bounds then follow from
  Theorems~\ref{sc:wellposed} and~\ref{sc:theorem}.



  \subsection{Proof of Theorem~\ref{thm:stability}} \label{sec:pf1}
  {The proof is divided into three steps. First, we construct a solution by reducing the Maxwell-UPML problem to three scalar equations. Second, we show that the constructed solution is the unique solution to \eqref{eq:general}. Finally, we establish the stability estimate of the solution.}
  
  {\it Step 1. Construction of a solution.}
  For each $j=1,2,3$, let $U_j$ solve
  \begin{equation}\label{mx:volume-potential}
    \begin{aligned}
      (-\Delta_{\tilde x}-k^2)U_j &=(B^{-1}J{\bm g})_j
      &\quad&\text{in }\Omega,\\
      \partial_j U_j&=0 &\quad&\text{on }\Gamma_j,\\
      U_j&=0 &\quad&\text{on }\Gamma_\ell\;(\ell\ne j).
    \end{aligned}
  \end{equation}
  {Noting $\Delta_{\tilde x}=B^{-1}\nabla\cdot(A\nabla)$ and $A,J$ are diagonal matrices, we find that the equation \eqref{mx:volume-potential} is equivalent to \eqref{eq:scalar-upml} with source $g=(J\bm g)_j=\alpha_j g_j$ and boundaries $\Gamma_N=\Gamma_j$, $\Gamma_D=\cup_{\ell\ne j}\Gamma_\ell$.} 
  Hence Theorem~\ref{sc:wellposed}
  yields a unique solution $\bm U=(U_1,U_2,U_3)\in H^2(\Omega)^3$ for $k>0$. 
  Then we define
  \begin{equation}\label{mx:volume-field}
    \phi=\operatorname{div}_{\tilde x}\bm U={\sum\nolimits_j \alpha_j^{-1}\partial_j U_j \in H^1(\Omega)},\qquad
    {\bm u}=J\bm U+k^{-2}\nabla\phi \in H(\Curl;\Omega).
  \end{equation}

  {\it Step 2. Well-posedness of solution for $k > 0$.}
  First, we prove that ${\bm u}$ is a solution to \eqref{eq:general}. 
  On $\Gamma_j$ the trace of $\partial_jU_j$ is zero by the Neumann condition.
  For $\ell\ne j$, the trace of $\partial_\ell U_\ell$ is the tangential derivative of the trace of $U_\ell$,
  which vanishes by the homogeneous Dirichlet condition. Therefore $\phi\in H^1_0(\Omega)$, and hence $\nabla\phi \in H_0(\operatorname{curl;\Omega})$.
  As \(J\) is diagonal,
  the Dirichlet conditions imply that \(\nu\times(J\mathbf U)=0\) on \(\partial\Omega\).
  Thus we have ${\bm u}\in H_0(\operatorname{curl;\Omega})$.

  Since $\curl\nabla\phi=0$ and $\Curl (J\bm U) = BJ^{-1}\Curl_{\tilde x} \bm U$, we have $A^{-1}\curl {\bm u}=J\curl_{\tilde x}\bm U \in H^1(\Omega)^3$. Applying the same curl identity again and using $\curl_{\tilde x}\curl_{\tilde x} =\nabla_{\tilde x}\operatorname{div}_{\tilde x} - \Delta_{\tilde x}$, we obtain
  \begin{align*}
    \curl(A^{-1}\curl{\bm u})
    &= BJ^{-1}(\nabla_{\tilde x}\phi-\Delta_{\tilde x}\bm U) = BJ^{-1}(J^{-1}\nabla\phi + k^2 \bm U + B^{-1}J\bm g) = A k^2 \bm u + \bm g
  \end{align*}
  in $L^2(\Omega)^3$.
  Hence ${\bm u}$ is a solution to \eqref{eq:general}. 
  
  Next, we prove the uniqueness. As $A$ is diagonal, we have
  $a(\bm v,\overline{\bm w}) =a(\bm w,\overline{\bm v})$ for all
  $\bm v,\bm w\in H_0(\operatorname{curl;\Omega})$. Suppose
  $\bm u_0 \in H_0(\operatorname{curl;\Omega})$ is a solution to \eqref{eq:general} with $\bm g = 0$,
  it satisfies $a(\bm u_0,\bm v)=0$ for every $\bm v\in H_0(\operatorname{curl;\Omega})$.
  Let $\bm q \in H_0(\operatorname{curl;\Omega})$ be the solution to
  $a(\bm q,\bm v) = (\overline{\bm u}_0,\bm v)$ for every $\bm v \in H_0(\Curl;\Omega)$, then
  \begin{equation}
    \|\bm u_0\|_0^2
    =a(\bm q,\overline{\bm u}_0)
    =a(\bm u_0,\overline{\bm q})=0,
  \end{equation}
  which yields $\bm u_0 = 0$. Hence, $\bm u$ defined in \eqref{mx:volume-field} is the unique solution to \eqref{eq:general}.  
  
  {\it Step 3. Stability estimate of solution for $k\ge 1$.}
  By Theorem \ref{sc:theorem}, we have 
  \begin{equation}\label{mx:potential-bound}
    k\|\bm U\|_0+\|\nabla\bm U\|_0+k^{-1}\|D^2\bm U\|_0
    \lesssim\|{\bm g}\|_0 .
  \end{equation}
  Moreover, a direct calculation gives
  \[
    \|\nabla\phi\|_0\lesssim\|D^2\bm U\|_0+\|\nabla\bm U\|_0,\qquad
    \|\curl\bm u\|_0\lesssim\|\nabla\bm U\|_0 .
  \]
  Inserting these estimates and \eqref{mx:potential-bound} into \eqref{mx:volume-field} yields \eqref{eq:volstab}. This completes the proof of Theorem \ref{thm:stability}. \qed

  \subsection{Proof of Theorem~\ref{thm:infsup}}\label{sec:pf2}

  For any $\bm w \in H_0(\curl;\Omega)$, let $\bm z \in H_0(\Curl;\Omega)$ solve the dual problem 
  \begin{align}
    a(\bm v,\bm z) = (\bm v,\bm w) \quad \forall \bm v \in H_0(\curl;\Omega). \label{eq:avz}
  \end{align} 
  Theorem \ref{thm:stability} gives $\|\bm z\|_{\curl,k} \lesssim \|\bm w\|_0$. Taking $\bm v = \bm w$ in \eqref{eq:avz} yields
  \begin{equation}\label{inf-sup-L2}
    \|\bm w\|_0^2
    =a(\bm w,{\bm z})
    \leq \|a(\bm w,\cdot)\|_* \|\bm z\|_{\curl,k}
    \lesssim\|a(\bm w,\cdot)\|_*\|\bm w\|_0.
  \end{equation}

  Next, take $\bm v = e^{-\mi\theta_*}\bm w$. Since $e^{-\mi\theta_*} \in W^{1,\infty}(\Omega)$, we have $\bm v \in H_0(\Curl;\Omega)$ and 
  \[
    \Curl \bm v = e^{-\mi\theta_*}\Curl\bm w + \nabla e^{-\mi\theta_*} \times \bm w.
  \]
  Thus $\|\bm v\|_{\Curl,k} \lesssim \|\bm w\|_{\Curl,k}$ for $k\ge 1$. By the Cauchy--Schwarz and Young's inequalities and \eqref{eq:rotated-ellipticity}, we obtain the following G{\aa}rding inequality
  \begin{equation}\label{est:Garding}
    \begin{aligned}
      |a(\bm w, \bm v)| &= |(e^{\mi\theta_*}A^{-1}\Curl\bm w, \Curl\bm w) + (A^{-1}\Curl\bm w,\nabla e^{-\mi\theta_*} \times \bm w) - k^2(e^{\mi\theta_*} A\bm w,\bm w)| \\
      &\ge c\|\Curl\bm w\|_{0}^2 - Ck^2\|\bm w\|_0^2.
    \end{aligned}
  \end{equation}
  Therefore, combining this with \eqref{inf-sup-L2}, we obtain
  \begin{equation*}
    \|\bm w\|^2_{\curl,k}\lesssim |a(\bm w, \bm v)|
      +k^2\|\bm w\|^2_0
      \lesssim \|a(\bm w,\cdot)\|_* \|\bm w\|_{\curl,k}
      +k^2 \|a(\bm w,\cdot)\|_*^2,
  \end{equation*}
  which implies that $\|\bm w\|_{\curl,k} \lesssim k \|a(\bm w,\cdot)\|_*$. Hence, by the arbitrariness of \(\bm w\), we get the lower bound 
  \begin{align}
    \beta_k = \inf_{\bm w \in H_0(\Curl;\Omega)\setminus\{0\}} \frac{\|a(\bm w,\cdot)\|_*}{\|\bm w\|_{\Curl,k}} \gtrsim k^{-1}. \label{inf-sup-lower}
  \end{align}
  
  Noting the fact that $a(\bm v,\bm w)=0$ for all $\bm v\in H_0(\Curl;\Omega)$ yields $\bm w=0$, the generalized Lax-Milgram Lemma 
  \cite[Theorem~2.22]{m03} gives unique solvability for every $G \in H_0(\Curl;\Omega)^*$ and \(\|\bm u\|_{\mathrm{curl},k} \lesssim k\|G\|_{*}\).

  For the upper bound of $\beta_k$, we take a cutoff function $\chi\in C_c^\infty(B_l) \setminus \{0\}$ and let 
  \[ 
    \bm w_k=\chi\bm b e^{\mathrm{i}k\bm d\cdot x} \quad\text{with}\quad
    |\bm b| = |\bm d| = 1, \;\; \bm b\cdot\bm d = 0.
  \]
  Obviously, $\bm w_k \in H_0(\operatorname{curl;\Omega})$ and $\|\bm w_k\|_{\mathrm{curl},k}\ge k\|\chi\|_0$.
  Since $A=I$ on the support of $\bm w_k$ and
  \[
    \curl\curl\bm w_k-k^2\bm w_k
    = e^{\mathrm{i}k\bm d\cdot x}
    \left[\nabla(\bm b\cdot\nabla\chi)-\bm b\Delta\chi
    +\mathrm{i}k\big(\bm d(\bm b\cdot\nabla\chi)
    -2\bm b(\bm d\cdot\nabla\chi)\big)\right],
  \]
  integrating by parts yield that $|a(\bm w_k,\bm v)| \lesssim k\|\bm v\|_0 \le \|\bm v\|_{\Curl,k}$ for every $\bm v \in H_0(\Curl;\Omega)$.
  This gives the upper bound $O(k^{-1})$ and completes the proof of Theorem \ref{thm:infsup}. \qed

  The following result shows that the stability estimates in Theorem~\ref{thm:stability} are sharp in wavenumber $k$.
  \begin{corollary}\label{mx:volume-sharpness}
    Let $S_k\bm g=\bm u$ denote the solution of \eqref{eq:general} for $\bm g\in L^2(\Omega)^3$. For all $k\ge1$, we have
    \[
      \sup_{\bm g\ne0}\frac{\|S_k\bm g\|_{\mathrm{curl},k}}{\|\bm g\|_0}
      \eqsim 1,\qquad
      \sup_{\bm g\ne0}\frac{\|S_k\bm g\|_0}{\|\bm g\|_0}\eqsim k^{-1}.
    \]
  \end{corollary}
  \begin{proof}
    Theorem~\ref{thm:stability} gives both upper bounds. For the lower bounds, take $\bm w_k$
    from the proof of Theorem~\ref{thm:infsup} and let $\bm g=\curl\curl\bm w_k-k^2\bm w_k$.
    By uniqueness, $S_k\bm g=\bm w_k$. Since $\|\bm w_k\|_0=\|\chi\|_0$,
    $\|\bm w_k\|_{\mathrm{curl},k}\ge k\|\chi\|_0$, and $\|\bm g\|_0\lesssim k$, the two lower bounds follow.
  \end{proof}

  \subsection{Proof of Theorem \ref{mx:truncation}}\label{sec:pf3}
  {We first prove a truncation convergence analysis for the scalar problem with mixed boundary, and then apply it to the three components of the auxiliary potential and to its stretched divergence. The latter application requires a scalar equation with a source in divergence form.

  {\it Step 1. Decay of the stretched solution near the outer boundary.}
  Let $u_g$ be the outgoing solution of
  \[
    -\Delta u_g-k^2u_g=g_0-\nabla\cdot\bm g_1
    \quad\text{in }\mathbb R^3,
    \qquad g=(g_0,\bm g_1)\in L^2(B_l)\times L^2(B_l)^3.
  \]
  The data is extended by zero before taking the divergence in the sense of distributions. We first assume that both \(g_0\) and \(\boldsymbol g_1\) vanish in a neighborhood of \(\partial B_l\). Denote the weighted norm $\|g\|_{0,k}^2:=\|g_0\|_{0,B_l}^2+k^2\|\bm g_1\|_{0,B_l}^2$. The stretched solution in the layer has the integral representation
  \[
    \tilde u_g(x)=\int_{B_l}
    \bigl( G_k(x,y)g_0(y)+\nabla_yG_k(x,y)\cdot\bm g_1(y)\bigr)\,\diff y, \qquad x\in\Omega\setminus\overline B_l,
  \]
  where the complex distance and stretched Green function are given by
  \[
    \rho(x,y)=\bigg(\sum_{j=1}^3(\tilde x_j-y_j)^2\bigg)^{1/2},
    \qquad G_k(x,y)=\frac{e^{\mi k\rho(x,y)}}{4\pi\rho(x,y)},
  \]  
  Thus, for $x \in \partial\Omega$ with $|x_j | = L_j$ and $y \in B_l$, as in \cite[(2.12)]{lwy26}, we have
  \[
    \operatorname{Im}\rho(x,y) \geq \frac{(x-y)\cdot\operatorname{Im}\tilde x}{|x-y|}
    \geq \frac{S_j|x_j-y_j|}{|x-y|}
    \geq \tau.
  \]
  The last inequality is strict in the relative interior of each face, while the preceding one is strict on edges and at corners.
  By continuity and compactness, we can choose $l_j<\tilde l_j<L_j$ and
  $\delta>0$, independently of $k$, such that
  \[
    \Ima\rho(x,y)\geq\tau+\delta
    \quad\text{on } \Omega_{\mathrm{out}}\times\overline B_l, \quad\text{with}\;\;
     \Omega_{\mathrm{out}}:=\Omega\setminus\overline B_{\tilde l}.
  \]
  The kernel estimates for $G_k(x,y)$ in~\cite[proof of Lemma~2.7]{lwy26} and $ke^{-k\delta}\lesssim1$ then yield   \begin{equation}\label{mx:outer-decay}
    \|\tilde u_g\|_{1,k, \Omega_{\mathrm{out}}}
    \lesssim k e^{-k(\tau+\delta)}
      \bigl(\|g_0\|_{0,B_l}+k\|\bm g_1\|_{0,B_l}\bigr)
    \lesssim e^{-k\tau}\|g\|_{0,k},
  \end{equation}

  {\it Step 2. Truncation error equation.} Let the truncated solution $\hat u_g\in V_D$ solve
  \[
    \langle \mathcal L_k^{\rm PML} \hat u_g, v \rangle = (A\nabla\hat u_g,\nabla v)-k^2(B\hat u_g,v)
    =(g_0,v)_{B_l}+(\bm g_1,\nabla v)_{B_l}
    \quad\forall v\in V_D.
  \]
  {Since the right-hand side belongs to $V_D^*$, this problem is well-posed for each fixed $k>0$ by Theorem~\ref{sc:wellposed}.} 
  The change of variables gives, in the sense of
  distributions,
  \[
    -\nabla\cdot(A\nabla\tilde u_g)-k^2B\tilde u_g=g_0-\nabla\cdot\bm g_1
    \quad\text{in }\Omega,
    \qquad \tilde u_g=u_g\quad\text{in }B_l.
  \]
  Choose a cutoff function satisfying $\chi\in C_c^\infty(\Omega)$ and $\chi=1$ in a neighborhood of $\overline B_{\tilde l}$.
  The product rule and the symmetry of $A$ give
  \begin{align*}
    \mathcal L_k^{\rm PML}(\chi\tilde u_g)
    &=g_0-\nabla\cdot\bm g_1-F_g \quad \text{with}\quad
    F_g :=2(A\nabla\chi)\cdot\nabla\tilde u_g
      +\nabla\cdot(A\nabla\chi)\,\tilde u_g.
  \end{align*}
  Since $\supp F_g \subset \Omega_{\mathrm{out}}$, we get $\|F_g\|_{0, \Omega_{\mathrm{out}}} \lesssim \|\tilde u_g\|_{1,k,\mathrm{out}}$. Denote the truncation error by $w_g:=\hat u_g-\chi\tilde u_g$. Then $w_g=\hat u_g-u_g$ in $B_l$, and $w_g \in V_D$ solves
  \begin{align}
    \mathcal L_k^{\rm PML}w_g=F_g\quad\text{in }\Omega. \label{eq:wgFg}
  \end{align}
  Then we can apply
  Theorem~\ref{sc:theorem} and
  \eqref{mx:outer-decay} to get
  \begin{equation}\label{mx:outer-bound}
    \begin{aligned}
      \|F_g\|_{0, \Omega_{\mathrm{out}}}+k\|\hat u_g\|_{0, \Omega_{\mathrm{out}}}
      &\leq\|F_g\|_{0, \Omega_{\mathrm{out}}}+k\|\chi\tilde u_g\|_{0, \Omega_{\mathrm{out}}} + k\|w_g\|_{0,\mathrm{out}}\lesssim \|\tilde u_g\|_{1,k, \Omega_{\mathrm{out}}} 
      \lesssim e^{-k\tau}\|g\|_{0,k}.
    \end{aligned}
  \end{equation}
    By density and Theorem \ref{sc:wellposed}, the bound for \(k\|\widehat u_g\|_{0,\Omega_{\rm out}}\) in \eqref{mx:outer-bound} extends to general \(g\).
    
  {\it Step 3. Duality argument.} To estimate the error \(w_g\), we set \(q=(q_0,\bm q_1):=(k^2\overline w_g,\nabla\overline w_g)\) in \(B_l\) and \(q=0\) elsewhere, and let \(\hat u_q \in V_D\) solve the dual problem
  \begin{align}
    \langle\mathcal L_k^{\rm PML}\hat u_q,v\rangle =(q_0,v)_{B_l}+(\bm q_1,\nabla v)_{B_l} \qquad \forall v\in V_D. \label{eq:uq}
  \end{align}
  Applying \eqref{mx:outer-bound} to $q$ and $\hat u_q$ therefore yields
  \[
    \|\hat u_q\|_{0,\Omega_{\mathrm{out}}}
    \lesssim k^{-1}e^{-k\tau}\|q\|_{0,k} = k^{-1}e^{-k\tau} \big(k^4\|w_g\|_{0,B_l}^2+k^2\|\nabla w_g\|_{0,B_l}^2\big)^{1/2} = e^{-k\tau}\|w_g\|_{1,k,B_l}.
  \]
  Testing \eqref{eq:uq} and \eqref{eq:wgFg} with $\overline{w}_g$ and $\overline{\hat u}_q$, respectively, and using \eqref{mx:outer-bound}, we get
  \begin{align*}
    \|w_g\|_{1,k,B_l}^2 &= \langle q,\overline{w}_g\rangle = \langle \mathcal L_k^{\rm PML}\hat u_q, \overline w_g \rangle = \langle \mathcal{L}_k^{\rm PML} w_g, \overline{\hat u}_q \rangle = \int_{\Omega_{\rm out}} F_g\hat u_q \diff x \lesssim e^{-2k\tau}\|g\|_{0,k}\|w_g\|_{1,k,B_l}, 
  \end{align*}
  which yields that
  \begin{align}
    \|\hat u_g - u_g\|_{1,k,B_l} \lesssim e^{-2k\tau}\|g\|_{0,k}. \label{est:scalar-truncation-error}
  \end{align}

  {\it Step 4. Maxwell truncation error.} Let $\bm U \in H_0(\Curl;\Omega) \cap H^2(\Omega)^3$ and $\phi \in H_0^1(\Omega)$ be given by \eqref{mx:volume-potential} and
  \eqref{mx:volume-field} with a compact supported source $\bm f$, then $\hat{\bm E} = \bm J \bm U + k^{-2}\nabla \phi \in H_0(\Curl;\Omega)$ is the truncated PML solution to \eqref{eq:PML}. Moreover, we define the corresponding full space potentials by
  \[
    -\Delta\bm U^0-k^2\bm U^0=\bm f\quad\text{in }\mathbb R^3,
    \qquad \phi^0:=\nabla\cdot\bm U^0,
  \]
  where each component of $\bm U^0$ satisfies the radiation condition. Hence $\bm E = \bm U^0 + k^{-2}\nabla \phi^0$ is the scattering solution to \eqref{eq:free}; see, e.g., \cite[Eq. (2.5)]{slw26}. Therefore, the Maxwell UPML truncation error is given by
  \begin{align}
    \hat{\bm E} - \bm E = (\bm U- \bm U^0) + k^{-2} \nabla(\phi - \phi^0) \quad \text{in } B_l.
  \end{align}
  
  Since $\supp \bm f \subset B_l$, we have
  \begin{align*}
    -\Delta U_j^0 - k^2 U_j^0 = f_j \quad \text{in }\mathbb R^3; \qquad 
    \mathcal L_k^{\rm PML}U_j=(J\bm f)_j=f_j \quad \text{in }\Omega.
  \end{align*}
  Applying \eqref{est:scalar-truncation-error} with source $g=(f_j,\bm 0)$ to each component yields
  \begin{align}
    \|\bm U-\bm U^0\|_{1,k,B_l}
    \lesssim e^{-2k\tau}\|\bm f\|_{0,B_l}. \label{est:U-U0}
  \end{align}
  A direct calculation yields $\nabla\cdot (B J^{-1} \bm U) = B \phi$. Taking the divergence of \eqref{eq:PML} and using \eqref{mx:volume-field}, we find
  \begin{align}
    \nabla\cdot\bm f
    &=-k^2\nabla\cdot(A\hat{\bm E}) 
    =-k^2\nabla\cdot(BJ^{-1}\bm U)-\nabla\cdot(A\nabla\phi)
    =-k^2B\phi-\nabla\cdot(A\nabla\phi)
    =\mathcal L_k^{\rm PML}\phi.  \label{eq:divf-Lphi}
  \end{align}
  By the proof of Theorem~\ref{thm:stability}, the stretched divergence
  has zero trace on every face. Its full space counterpart is the outgoing
  solution of
  \[
    -\Delta\phi^0-k^2\phi^0=\nabla\cdot\bm f
    \quad\text{in }\mathbb R^3.
  \]
  We now apply \eqref{est:scalar-truncation-error} with pure Dirichlet conditions to get
  \begin{align}
    \|\phi-\phi^0\|_{1,k,B_l}
    \lesssim e^{-2k\tau}\|(0,-\bm f)\|_{0,k}
    =k e^{-2k\tau}\|\bm f\|_{0,B_l},
  \end{align}
  which together with \eqref{est:U-U0} gives \eqref{eq:maxwell-upml-truncation} and completes the proof of Theorem \ref{mx:truncation}.} \qed

  \section{EEM and Preasymptotic error analysis}\label{en:fe:section}

  We consider both families of linear edge element on a quasi-uniform, shape-regular family
  of conforming affine tetrahedral meshes $\mathcal T_h$ of $\Omega$. For 
  $K \in \mathcal{T}_h$, we let $h_K = \operatorname{diam}K$ and set $h = \max_{K\in\mathcal T_h}h_K$.

  \subsection{The linear EEM and interpolation}

  On each element $K \in \mathcal{T}_h$, let
  \[
    {\mathcal N^{\mathrm I}_1(K)=[\mathbb P_0(K)]^3+
    x\times[\mathbb P_0(K)]^3},\qquad
    \mathcal N^{\mathrm{II}}_1(K)=[\mathbb P_1(K)]^3 .
  \]
  Here $\mathbb P_r(K)$ consists of polynomials of total degree at most $r$. For ${\rm F} \in \{\rm I,II\}$, we define the space
  \[
    V_h^{\rm F}=\{\bm v_h\in H_0(\curl;\Omega):\ \bm v_h|_K\in\mathcal N_1^{\rm F}(K)
    \;\;\text{for all }K\in\mathcal T_h\}.
  \]
  For simplicity, we write $V_h$ for either space $V_h^{\mathrm I}$ or $V_h^{\mathrm{II}}$. 
  The EEM for \eqref{eq:weak} is to find \(\bm{E}_h\in V_h\) such that
  \begin{equation}\label{en:fe:discrete}
    a(\bm{E}_h,\bm v_h)=(\bm f,\bm v_h)\qquad\forall\bm v_h\in V_h .
  \end{equation}

  
  Let \(W_h^{\mathrm{RT}}\) be the lowest-order Raviart--Thomas space with zero normal trace. We denote by \(\pi_h^{\curl}\) and \(\pi_h^{\diver}\) the canonical interpolation operators associated with \(V_h^{\mathrm I}\) and \(W_h^{\mathrm{RT}}\), respectively. Since \(V_h^{\mathrm I}\subset V_h^{\mathrm{II}}\), we can use \(\pi_h^{\curl}\bm v\) as an approximant for both families. 
  For $\bm v \in H_0(\Curl;\Omega)$ such that $\bm v|_K,\,\Curl \bm v|_K \in H^1(K)^3$ on each $K\in \mathcal{T}_h$, these operators satisfy the commuting property (see \cite[ Lemmas 5.38 and 5.40]{m03}):
  \begin{equation*}
        \operatorname{curl}(\pi_h^{\mathrm{curl}}\boldsymbol v)
    =\pi_h^{\mathrm{div}}(\operatorname{curl}\boldsymbol v).
  \end{equation*}

  \begin{lemma}\label{en:lin:approx}
    Let $\bm v \in H_0(\Curl;\Omega)\cap H^1(\Omega)^3$. Then $\pi^{\Curl}_h \bm v$ is well defined in each of the following cases.
    \begin{enumerate}
      \renewcommand{\labelenumi}{\textup{(\roman{enumi})}}
      \item If $\Curl \bm v \in H^1(\Omega)^3$ and $kh\leq 1$, then
        \begin{equation}\label{en:lin:interp}
          {\inf_{\bm v_h\in V_h}\|\bm v-\bm v_h\|_{\mathrm{curl},k}
          \le \|\bm v-\pi_h^{\operatorname{curl}}\bm v\|_{\mathrm{curl},k}}
          \lesssim h\big(k|\bm v|_{1}+|\curl\bm v|_{1}\big).
        \end{equation}
      \item If \(\curl\bm v\in W_h^{\mathrm{RT}}\), then
        \begin{equation}\label{en:lin:commute}
          \curl \pi_h^{\curl}\bm v=\curl\bm v,\qquad
          \|\bm v-\pi_h^{\curl}\bm v\|_0\lesssim h|\bm v|_{1}.
        \end{equation}
        In particular, \eqref{en:lin:commute} holds if $\operatorname{curl}\boldsymbol v=\operatorname{curl}\boldsymbol v_h$ for some $\boldsymbol v_h$ from either edge element family.
    \end{enumerate}
  \end{lemma}
  \begin{proof}
    Let \(\widehat{\boldsymbol v}\) be the covariant Piola pullback of \(\boldsymbol v|_K\) to the reference tetrahedron \(\widehat K\). Following the proof of \cite[Theorem 5.41]{m03} with \(s=1\) and using the scaling estimates in \cite[Lemma 5.43]{m03}, we obtain
    \begin{equation}\label{eq:picurl-local}
        \begin{aligned}
        \|\boldsymbol v-\pi_h^{\mathrm{curl}}\boldsymbol v\|_{0,K}
        \lesssim h_K^{1/2}\left(
        |\widehat{\boldsymbol v}|_{H^1(\widehat K)}
        +|\widehat{\mathrm{curl}}\,\widehat{\boldsymbol v}|_{H^1(\widehat K)}
        \right)
        \lesssim h_K|\boldsymbol v|_{H^1(K)}
        +h_K^2|\mathrm{curl}\,\boldsymbol v|_{H^1(K)}.
        \end{aligned}
    \end{equation}
    Moreover, the commuting property and the standard Raviart–Thomas interpolation estimate yield
    \[
        \begin{aligned}
        \|\mathrm{curl}(\boldsymbol v-\pi_h^{\mathrm{curl}}\boldsymbol v)\|_0
        =\|\mathrm{curl}\,\boldsymbol v-\pi_h^{\mathrm{div}}\mathrm{curl}\,\boldsymbol v\|_0\lesssim h|\mathrm{curl}\,\boldsymbol v|_{H^1}.
        \end{aligned}
    \]
    Combining the above estimates with \(kh\leq1\) and \(\pi_h^{\mathrm{curl}}\boldsymbol v\in V_h^{\mathrm I}\subseteq V_h\) yields \eqref{en:lin:interp}. 

    For case (ii), since \(\mathrm{curl}\,\boldsymbol v\in W_h^{\mathrm{RT}}\) and \(\mathrm{div}\,\mathrm{curl}\,\boldsymbol v=0\), we have that \(\mathrm{curl}\,\boldsymbol v\) is piecewise constant. Hence, by the commuting property, $\mathrm{curl}\,\pi_h^{\mathrm{curl}}\boldsymbol v =\pi_h^{\mathrm{div}}\mathrm{curl}\,\boldsymbol v =\mathrm{curl}\,\boldsymbol v.$
    Moreover, \eqref{eq:picurl-local} gives
    \[
    \begin{aligned}
    \|\boldsymbol v-\pi_h^{\mathrm{curl}}\boldsymbol v\|_{0,K}
    &\lesssim h_K|\boldsymbol v|_{H^1(K)}
    +h_K^2|\mathrm{curl}\,\boldsymbol v|_{H^1(K)}=h_K|\boldsymbol v|_{H^1(K)}.
    \end{aligned}
    \]
    Summing over all elements yields \eqref{en:lin:commute}. The last assertion follows from \(\mathrm{curl}\,V_h^{\mathrm I}\subseteq\mathrm{curl}\,V_h^{\mathrm{II}}\subseteq W_h^{\mathrm{RT}}\). 
  \end{proof}

  \begin{lemma}[Super-approximation]\label{en:lin:super-approximation}
    Let $m\in W^{1,\infty}(\Omega)$ and $\bm w_h\in V_h$. Define $D_h^m\bm w_h\in V_h$
    by multiplying all tangential moments on each edge $e$ by $m(x_e)$, where $x_e$ is its midpoint. Then
    \begin{equation}\label{en:lin:super}
      \begin{aligned}
        \|m\bm w_h-D_h^m\bm w_h\|_0
        &\le C h\|\nabla m\|_{L^\infty(\Omega)}\|\bm w_h\|_0,\\
        \|\curl(m\bm w_h-D_h^m\bm w_h)\|_0
        &\le C\|\nabla m\|_{L^\infty(\Omega)}
        \big(\|\bm w_h\|_0+h\|\curl\bm w_h\|_0\big).
      \end{aligned}
    \end{equation}
  \end{lemma}
  \begin{proof}
    The estimates follow from the local bounds in \cite[Proposition~12.5 and Lemma~12.1]{eg21fe1}
    applied elementwise.
  \end{proof}

  \subsection{Helmholtz decompositions}\label{en:fe:helmholtz}

  In this subsection, we introduce both the Helmholtz decomposition and the discrete
  decomposition, see \cite[Sections~3.7, 7.2.1, and~8.2.3]{m03}.

  For $\bm v\in L^2(\Omega)^3$, let $\phi\in H_0^1(\Omega)$ be the unique solution of
  \[
    (\nabla\phi,\nabla q)=(\bm v,\nabla q)\qquad \forall q\in H_0^1(\Omega).
  \]
  Denote the $L^2$-orthogonal projections onto the gradient and divergence-free
  components by $\Pigrad$ and $\Picurl$, respectively. Thus $\Pigrad\bm v=\nabla\phi$
  and $\Picurl\bm v=\bm v-\nabla\phi$.  Define the divergence-free space by
  \[Z={\Pi^{\Curl}(H_0(\curl;\Omega))}=\{\bm z\in H_0(\curl;\Omega):\diver\bm z=0\text{ in }\Omega\}.\]
  For $\bm v\in H_0(\curl;\Omega)$, we have the
  $L^2$-orthogonal decomposition
  \begin{align}\label{continuous-Helm-decomp}
    H_0(\curl;\Omega)=Z\oplus\nabla H_0^1(\Omega),\qquad
    \bm v=\Picurl\bm v+\Pigrad\bm v,\qquad \curl \Picurl\bm v=\curl\bm v .
  \end{align}
  {On the convex box $\Omega$, any \(\bm v\in H(\curl;\Omega)\cap H(\diver;\Omega)\) with zero tangential or normal trace belongs to \(H^1(\Omega)^3\) by \cite[Theorem~2.17]{abdg98} and satisfies the following  identity by \cite[Corollary~6 and Remark~8]{bp16}:
  \begin{equation}\label{eq:gaffney}
    |\bm v|_1^2=\|\curl\bm v\|_0^2+\|\diver\bm v\|_0^2.
  \end{equation}
  In particular, applying \eqref{eq:gaffney} to the divergence-free component \(\Picurl\bm v\) and noting $\Div \Picurl \bm v = 0$ give
  }
  \[
    |\Picurl\bm v|_1=\|\curl\Picurl\bm v\|_0=\|\curl\bm v\|_0
    \qquad\forall\bm v\in H_0(\curl;\Omega).
  \]

  Let \(S_h \subset H_0^1(\Omega)\) be the space of continuous piecewise linear or quadratic polynomials for the first or second family, respectively. 
  Then for $\bm v_h \in V_h$, we have the following discrete Helmholtz decomposition:
  \begin{align}\label{discrete-Helm-decomp}
    V_h=Z_h\oplus G_h,   \qquad
    {\bm v_h = \Picurl_h\bm v_h + \Pigrad_h\bm v_h,}
  \end{align}
  where
  \[
    G_h=\nabla S_h
    =\{\boldsymbol{v}_h\in V_h:
    \operatorname{curl}\boldsymbol{v}_h=0\}, \qquad
    Z_h:=\{\boldsymbol{v}_h\in V_h: (\boldsymbol{v}_h,\nabla q_h)=0 \;\;\text{for all}\;\; q_h\in S_h\}.
  \]

  \begin{lemma}\label{en:lin:lift}
    For every $\bm y_h\in Z_h$, we have
    \begin{equation}\label{en:lin:gap}
      \|\bm y_h-\Picurl\bm y_h\|_0\le C h\|\curl\bm y_h\|_0 .
    \end{equation}
  \end{lemma}
  \begin{proof}
    Since \(\mathrm{curl}\,\Pi^{\mathrm{curl}}\boldsymbol y_h=\mathrm{curl}\,\boldsymbol y_h\), Lemma \ref{en:lin:approx} {\rm (ii)} yields $\boldsymbol y_h-\pi_h^{\mathrm{curl}}\Pi^{\mathrm{curl}}\boldsymbol y_h\in G_h.$ 
    Since \(G_h\subset\nabla H_0^1(\Omega)\) and \(\boldsymbol y_h\in Z_h\), both \(\Pi^{\mathrm{curl}}\boldsymbol y_h\) and \(\boldsymbol y_h\) are orthogonal to \(G_h\). Hence, by Lemma \ref{en:lin:approx} {\rm (ii)}, we have
    \[
      \|\bm y_h-\Picurl\bm y_h\|_0^2
      =(\bm y_h- \Picurl \bm y_h,\pi_h^{\operatorname{curl}}\Picurl\bm y_h-\Picurl\bm y_h)
      \le Ch\|\bm y_h-\Picurl\bm y_h\|_0| \Picurl\bm y_h|_{H^1},
    \]
    which, together with 
    $|\Picurl\bm y_h|_{H^1} = \|\curl \bm y_h\|_0$, gives \eqref{en:lin:gap}. This completes the proof.
  \end{proof}

  We next derive a div–curl estimate that applies to both the UPML equation and its adjoint.

  \begin{lemma}\label{en:lin:weber}
    Let \(A_0\) be either \(A\) or \(A^*\). Suppose that
    \[
      {\bm v\in H(\curl;\Omega),\qquad A_0\bm v\in H(\diver;\Omega),\qquad
      \bm v\times\nu=0\ \text{or}\ (A_0\bm v)\cdot\nu=0
      \;\;\text{on }\partial\Omega.}
    \]
    Then \(\bm v\in H^1(\Omega)^3\) and
    \begin{equation}\label{en:lin:weber-bound}
      |\bm v|_1\lesssim \|\curl\bm v\|_0+
      \|\operatorname{div}(A_0\bm v)\|_0+\|\bm v\|_0 .
    \end{equation}
    {In particular, let \(k\ge1\) and suppose that
    \[
      \bm u\in H_0(\curl;\Omega),\qquad
      \curl(A_0^{-1}\curl\bm u)-k^2A_0\bm u=\bm F\in L^2(\Omega)^3 .
    \]
    Then \(\curl\bm u\in H^1(\Omega)^3\). If in addition \(\bm F\in H(\diver;\Omega)\), then \(\bm u\in H^1(\Omega)^3\) and
    \begin{align}
      k|\bm u|_1+|\curl\bm u|_1
      \lesssim k\|\bm u\|_{\curl,k}+\|\bm F\|_0+k^{-1}\|\diver\bm F\|_0.\label{en:lin:weber-bound1}
    \end{align}}
  \end{lemma}
  \begin{proof}
    By conjugation it suffices to prove \eqref{en:lin:weber-bound} for \(A_0=A\). Let \(\bm v=\bm z+\nabla\phi\), where for zero tangential trace \(\nabla\phi=\Pigrad\bm v\), while for zero weighted normal trace, $\phi \in H^1(\Omega)$ satisfies $\int_\Omega\phi \diff x = 0$ and $(\bm v,\nabla q)=(\nabla\phi,\nabla q)$ for all $q\in H^1(\Omega)$.     
    In both cases we have
    \begin{equation*}
      \operatorname{div}\bm z=0, \qquad \curl\bm z=\curl\bm v, \qquad 
      \|\bm z\|_0^2 + \|\nabla\phi\|_0^2 = \|\bm v\|_0^2.
    \end{equation*}
    In the first case $\phi \in H_0^1(\Omega)$, hence $\nabla \phi \times {\nu} = 0$ and then 
    $\bm z\times {\nu}=(\bm v-\nabla \phi)\times {\nu}=0$. In the second, integration by parts gives $\langle \bm z \cdot  {\nu},q\rangle = 0$
    for all $q\in H^1(\Omega)$, hence $\bm z \cdot {\nu} = 0$. 
    {Thus }$\bm z\in H^1(\Omega)^3$, {and \eqref{eq:gaffney} gives} 
    \[
      {|\bm z|_1=\|\curl\bm z\|_0=\|\curl\bm v\|_0.}
    \]
    Furthermore, the potential satisfies
    \[
      -\operatorname{div}(A\nabla\phi)-B\phi
      =\operatorname{div}(A\bm z)-\operatorname{div}(A\bm v)-B\phi.
    \]
    In the first case $\phi|_{\partial\Omega} = 0$. In the second, since $A$ is diagonal, $\bm z\cdot\nu=0$ yields
    $(A\bm z)\cdot{\nu}=0$, and then $(A\nabla\phi)\cdot{\nu}=0$. Applying Lemma~\ref{sc:regularity}
    with $k=1$, the above estimates, and Poincar\'e's inequality yield
    \begin{equation*}
      \|D^2\phi\|_0  \lesssim\| \bm z \|_1 + \|\Div (A\bm v)\|_0 + \|\phi\|_0 \lesssim \|\bm v\|_0 + \|\Curl\bm v\|_0 + \|\Div(A\bm v)\|_0.
    \end{equation*}
    Thus the triangle inequality $|\bm v|_{1} \leq|\bm z|_1 + \|D^2\phi\|_0$ gives \eqref{en:lin:weber-bound}.

    {For the second assertion, let \(\bm q=A_0^{-1}\curl\bm u\). Since $\Curl H_0(\Curl;\Omega) \subset H_0(\Div;\Omega)$, we get
    \[
      A_0\bm q=\curl\bm u\in H_0(\diver;\Omega),\qquad
      \diver(A_0\bm q)=0,\qquad \curl\bm q=k^2A_0\bm u+\bm F .
    \]
    Applying \eqref{en:lin:weber-bound} to \(\bm q\) and using the Lipschitz continuity of \(A_0\) give
    \begin{align}
      \|\Curl \bm u\|_1 = \|A_0\bm q\|_1 \lesssim \|\bm q\|_1 \lesssim \|\Curl\bm q\|_0+\|\bm q\|_0 \lesssim k \|\bm u\|_{\Curl,k} + \|\bm F\|_0. \label{est:curlu}
    \end{align}
    Hence $\Curl \bm u \in H^1(\Omega)^3$. Moreover, if $\bm F \in H(\Div;\Omega)$, we get $\Div(A_0\bm u) = -k^{-2}\Div \bm F$. Thus $\bm u \in H^1(\Omega)^3$. Applying \eqref{en:lin:weber-bound} to $\bm u$ yields
    \begin{align*}
      |\bm u|_1 &\lesssim \|\Curl \bm u\|_0 + k^{-2}\|\Div\bm F\|_0 + \|\bm u\|_0 \lesssim \|\bm u\|_{\Curl,k} + k^{-2}\|\Div\bm F\|_0.
    \end{align*}
    which together with \eqref{est:curlu} gives \eqref{en:lin:weber-bound1}. This completes the proof.}
  \end{proof}

  \subsection{The elliptic projection}
  In this subsection, we first construct a new phase-weighted operator and use it to correct the indefinite Maxwell sesquilinear form. Then we define the elliptic projection which is useful for the duality argument in error analysis.

  For any $\bm w\in H_0(\curl;\Omega)$ and {$\bm w_h \in V_h$}, we define the weighted operators $T$ and $T_h$, respectively, by
  \begin{equation}\label{en:fe:omega-test}
    T\bm w
    =e^{-\rm i \theta_*} \Picurl\bm w
      -e^{\rm i \theta_*} \Pigrad\bm w, \qquad T_h \bm w_h = D_h^{e^{\rm -i \theta_*}}{\Picurl_h\bm w_h}
      -D_h^{e^{\rm i\theta_*}}{\Pigrad_h\bm w_h},
  \end{equation}
  {where $D_h^m$ is defined in Lemma \ref{en:lin:super-approximation}.} A direct calculation gives
  $\|T\bm w \|_{\mathrm{curl},k}\lesssim\|\bm w\|_{\mathrm{curl},k}$ for $k\ge1$. Moreover,
    \begin{equation*}
      \begin{aligned}
        a(\bm w, T\bm w) &= (A^{-1}\curl \bm w, e^{\rm -i\theta_*} {\curl \bm w}
          + \nabla e^{-\rm i \theta_*}\times \Picurl\bm w
          - \nabla e^{\rm i\theta_*}\times \Pigrad\bm w )\\
        & \qquad -k^2(A\bm (\Picurl\bm w+\Pigrad\bm w),e^{-\rm i \theta_*}\Picurl\bm w
          - e^{\rm i \theta_*}\Pigrad\bm w)
      \end{aligned}
    \end{equation*}
     It follows from \eqref{eq:rotated-ellipticity} and Cauchy--Schwarz inequality that
    \begin{align*}
      \operatorname{Re}a(\boldsymbol w,T\boldsymbol w)
      &\geq c(\|\operatorname{curl}\boldsymbol w\|_0^2
      +k^2\|\Pigrad \bm w\|_0^2)
      -C\big(\|{\operatorname{curl} \bm w}\|_0\|\boldsymbol w\|_0+k^2(\|\Picurl \bm w\|_0^2
      +\|\Picurl \bm w\|_0\|\Pigrad \bm w\|_0)\big).
    \end{align*}
    {For sufficiently large $k$,} Young's inequality yields the G{\aa}rding inequality
    \begin{equation}\label{en:fe:rotation}
      {\Rea a(\bm w,T\bm w) \geq c_1\|\bm w\|_{\mathrm{curl},k}^2-c_2 k^2\|\Picurl\bm w\|_0^2,}
    \end{equation}
    where $c_1,c_2>0$ are independent of $k$.
  
  {Recalling $\theta = \max_j\|\theta_j\|_{L^{\infty}(I_j)}$,} for a constant $\Upsilon>0$ to be chosen later, we define
  \begin{equation}\label{en:lin:form}
    b(\bm w,\bm v)=a(\bm w,\bm v)+
    \Upsilon k^2(\Picurl\bm w,e^{\rm i (\theta-\theta_*)}\bm v) \quad \forall \bm w, \bm v \in H_0(\curl;\Omega).
  \end{equation}

  \begin{lemma}\label{lem:b}
    Let $T$ and $T_h$ be defined in \eqref{en:fe:omega-test}, respectively.
    There exist constants $\Upsilon>0$ , $k_0\ge1$, and $0<c_0\leq 1$ such that if \(k\geq k_0\) and $kh\leq c_0$, then for every $\bm w,\bm v \in H_0(\Curl;\Omega)$ and $\bm w_h \in V_h$,
    \begin{alignat}{2}
      &\Rea b(\bm w, T\bm w) \gtrsim \|\bm w\|_{\Curl,k}^2, &\quad &|b(\bm w,\bm v)| \lesssim \|\bm w\|_{\Curl,k}\|\bm v\|_{\Curl,k}, \label{eq:b-continue}\\
      &\Rea b(\bm w_h, T_h\bm w_h) \gtrsim \|\bm w_h\|^2_{\Curl,k}, &\quad & {\|T_h\bm w_h\|_{\Curl,k} \lesssim \|\bm w_h\|_{\Curl,k}.} \label{eq:b-discrete}
    \end{alignat}
    {Moreover, \eqref{eq:b-discrete} shows that $T_h\colon V_h\to V_h$ is bijective.} 
  \end{lemma}
\begin{proof}

    A direct calculation gives the {continuity} of $b$. 
    {Choose \(k_0\) so that \eqref{en:fe:rotation} holds for \(k\ge k_0\) and take \(\Upsilon\) such that \(\Upsilon\cos\theta\ge c_2\). By orthogonality and \(\cos(\theta-2\theta_*)\ge\cos\theta>0\),  \eqref{en:fe:rotation} and \eqref{en:lin:form} yield
    \begin{align*}
        \Rea b(\bm w,T\bm w) &= \Rea a(\bm w, T\bm w) + \Upsilon k^2 \Rea
        (e^{-\rm i (\theta-2\theta_*)}\Picurl \bm w, \Picurl \bm w) \\
        &\ge c_1\|\bm w\|_{\mathrm{curl},k}^2+(\Upsilon\cos\theta-c_2)k^2\|\Picurl\bm w\|_0^2 \; \ge c_1\|\bm w\|_{\mathrm{curl},k}^2.
    \end{align*}
    This also} gives 
    $\Rea b(\bm w_h,T\bm w_h)\ge c_1 \| \bm w_h\|_{{\rm curl},k}^2$. Since $\Pi^{\mathrm{curl}}{\Pigrad_h\bm w_h}=0$
    and $\Pi^\nabla{\Pigrad_h\bm w_h}={\Pigrad_h\bm w_h}$, {we have 
    \begin{align*}
      \Picurl \bm w_h = \Picurl\Picurl_h\bm w_h=\Picurl_h\bm w_h - \Pigrad\Picurl_h\bm w_h, \qquad\Pigrad\bm w_h = \Pigrad\Picurl_h \bm w_h+\Pigrad_h\bm w_h.
    \end{align*}
    Let $m = e^{-\rm i \theta_*}$. Then $T\bm w_h = m\Picurl_h\bm w_h - m^*\Pigrad_h\bm w_h - (m+m^*)\Pigrad\Picurl_h \bm w_h$. Hence,} using Lemma~\ref{en:lin:lift},  
    \begin{equation}\label{eq:T}
      \begin{aligned}
        \big\|T\bm w_h-({m\Picurl_h\bm w_h}-{m^*\Pigrad_h\bm w_h})\big\|_{\mathrm{curl},k}        &=\|2\cos\theta_*\,\Pi^\nabla{\Picurl_h\bm w_h}\|_{\operatorname{curl},k} \\
        &\lesssim (1+k)\|\Pigrad {\Picurl_h\bm w_h}\|_0 \lesssim kh\|\bm w_h\|_{\mathrm{curl},k} .
      \end{aligned}
    \end{equation}
    Applying triangle inequality,
    \eqref{eq:T}, and Lemma \ref{en:lin:super-approximation} yields
    \begin{equation*}
      \begin{aligned}
        \|T\bm w_h- T_h\bm w_h\|_{\operatorname{curl},k} &\leq \big\|T\bm w_h
          -({m\Picurl_h\bm w_h}-{m^*\Pigrad_h\bm w_h})
          \big\|_{\operatorname{curl},k} \\
        &\qquad + {\big\|m\Picurl_h\bm w_h -D_h^m \Picurl_h\bm w_h \big\|_{\Curl,k} + \big\|m^*\Pigrad_h\bm w_h -D_h^{m^*} \Pigrad_h\bm w_h \big\|_{\Curl,k}}  \\
        &\lesssim (kh+h+k^{-1}) \|\bm w_h\|_{\operatorname{curl},k}.
      \end{aligned}
    \end{equation*}
    {By the continuity of \(b\) and the boundedness of $T$, choosing \(c_0\) and \(k_0\) so that \((kh+h+k^{-1})\) is sufficiently small, we get $\|T_h \bm w_h\|_{\operatorname{curl},k} \lesssim \|\bm w_h\|_{\operatorname{curl},k}$.} Moreover,  
    \begin{equation}\label{est:Rebh}
        \operatorname{Re} b(\bm w_h,T_h\bm w_h) = \Rea b(\bm w_h, T_h\bm w_h-T \bm w_h)
      +\Rea b(\bm w_h, T \bm w_h)\ge (c_1/2)\|\bm w_h\|_{\mathrm{curl},k}^2.
    \end{equation}
     Then $T_h\colon V_h\to V_h$ is injective and hence bijective. Therefore we complete the proof.
\end{proof}

  For any $\bm v \in H_0(\curl;\Omega)$, we define the elliptic projection $R_h\bm v\in V_h$ by
  \[
    b(\bm w_h,R_h\bm v)= b(\bm w_h,\bm v)\qquad \forall \bm w_h\in V_h.
  \]
  The following lemma gives the error estimates for the elliptic operator.

  \begin{lemma}\label{en:lin:proj}
    Under the conditions of Lemma~\ref{lem:b}, the projection operator $R_h$
    is well-defined and satisfies
    \begin{equation}\label{en:lin:projection-error}
      \|\bm v-R_h \bm v\|_{\mathrm{curl},k}\lesssim
      \inf_{\bm v_h\in V_h}\|\bm v-\bm v_h\|_{\mathrm{curl},k},
      \qquad 
      \big\|\Picurl(e^{\rm -i\theta_*}(\bm v- R_h \bm v)) \big\|_0
        \lesssim h\|\bm v- R_h \bm v\|_{\mathrm{curl},k}.
    \end{equation}
  \end{lemma}
  \begin{proof}
    {The well-posedness of $R_h$ follows from the Lax-Milgram lemma applied to $b(\cdot,T_h\cdot)$. 
    For any $\bm v_h\in V_h$, choose $\bm w_h\in V_h$ such that $T_h\bm w_h=R_h\bm v-\bm v_h$. By \eqref{eq:b-discrete}, projection orthogonality and \eqref{eq:b-continue},
    \[
      \|\bm w_h\|_{\curl,k}^2
      \lesssim \Rea b(\bm w_h,T_h\bm w_h)
      =\Rea b(\bm w_h,\bm v-\bm v_h)
      \lesssim \|\bm w_h\|_{\curl,k}\|\bm v-\bm v_h\|_{\curl,k}.
    \]
    Applying the second bound of \eqref{eq:b-discrete} yields
    \[
      \|R_h\bm v-\bm v_h\|_{\curl,k}
      =\|T_h\bm w_h\|_{\curl,k}
      \lesssim\|\bm w_h\|_{\curl,k}
      \lesssim\|\bm v-\bm v_h\|_{\curl,k}.
    \]
    The first estimate of \eqref{en:lin:projection-error} follows by the triangle inequality.

    Since \(b\) is a compact perturbation of \(a\), Theorem \ref{thm:infsup} and \eqref{eq:b-continue} imply the invertibility of the operator induced by \(b\) by the Fredholm alternative. 
    Let $\bm \varphi=\bm v-R_h\bm v$ and $\bm g=\Picurl(e^{\mi(\theta-\theta_*)}\bm \varphi)$. Let $\bm u\in H_0(\curl;\Omega)$ be the solution to the following problem:
    \[
      b(\bm u,\bm w)=(\bm g,e^{\mi(\theta-\theta_*)}\bm w)
      \qquad\forall\bm w\in H_0(\curl;\Omega).
    \]
    Taking $\bm w=T\bm u$ and using \eqref{eq:b-continue} give
    $k\|\bm u\|_{\curl,k}\lesssim\|\bm g\|_0$. By \eqref{en:lin:form},
    \[
      a(\bm u,\bm w)
      =\big(e^{-\mi(\theta-\theta_*)}(\bm g-\Upsilon k^2\Picurl\bm u),\bm w\big) \qquad \forall \bm w \in H_0(\Curl;\Omega).
    \]
    Since both $\bm g$ and $\Picurl\bm u$ are divergence-free and $\theta_*\in W^{1,\infty}(\Omega)$, the $H(\diver;\Omega)$ norm of the right-hand side is bounded by $C\|\bm g\|_0$. Hence \eqref{en:lin:weber-bound1} yields
    \[
      k|\bm u|_1+|\curl\bm u|_1 \lesssim k\|\bm u\|_{\Curl,k} + \|\bm g-\Upsilon k^2\Picurl\bm u\|_0 \lesssim\|\bm g\|_0.
    \]
    By the orthogonality of both projections, \eqref{eq:b-continue} and \eqref{en:lin:interp}, we obtain
    \[
      \begin{aligned}
        \|\bm g\|_0^2
        &=(\bm g,e^{\mi(\theta-\theta_*)}\bm \varphi)
        =b(\bm u-\pi_h^{\curl}\bm u,\bm \varphi)
        \lesssim h\bigl(k|\bm u|_1+|\curl\bm u|_1\bigr)
        \|\bm \varphi\|_{\curl,k}
        \lesssim h\|\bm g\|_0\|\bm \varphi\|_{\curl,k}.
      \end{aligned}
    \]
    The second estimate of \eqref{en:lin:projection-error} follows since $\theta$ is constant.
    This completes the proof.}
  \end{proof}

  \subsection{Preasymptotic error estimates for EEM}

  \begin{theorem}\label{en:fe:linear}
    Let $\hat{\bm E}$ and $\bm E_h$ be the truncated PML solution to \eqref{eq:weak} and the discrete solution to \eqref{en:fe:discrete} for either family, respectively. There exist $k_0\ge1$
    and ${C_0}>0$, independent of $k,h$, and $\bm f$, such that if
    \begin{equation}\label{en:lin:mesh}
      {k\ge k_0,} \qquad k^3h^2\le {C_0},
    \end{equation}
    the following error estimates hold
    \begin{align}
      {\|\Picurl(\hat{\bm E}-\bm{E}_h)\|_0}
      &\lesssim kh\inf_{\bm v_h\in V_h}\|\hat{\bm E}-\bm v_h\|_{\mathrm{curl},k}, \label{eq:Picurlk} \\
      \|\hat{\bm E}-\bm{E}_h\|_{\mathrm{curl},k}
      &\lesssim(1+k^2h)\inf_{\bm v_h\in V_h}\|\hat{\bm E} -\bm  v_h\|_{\mathrm{curl},k}.\label{eq:error:energy}
    \end{align}
  \end{theorem}
  \begin{proof}
    Let $\bm z\in H_0(\curl;\Omega)$ be the solution to the following dual problem:
    \begin{align}
        a(\bm v,\bm z)=(\bm v,\Picurl(\hat{\bm E}-\bm{E}_h))\quad \forall \bm v\in H_0(\curl;\Omega).
    \end{align}
    {Since $\Picurl(\hat{\bm E}-\bm E_h)$ is divergence-free, applying Theorem~\ref{thm:stability} to $\overline{\bm z}$ and \eqref{en:lin:weber-bound1} to $\bm z$ with $A_0=A^*$ yields
    \begin{equation}\label{eq:z}
      \|\bm z\|_{\curl,k}+|\bm z|_1+k^{-1}|\curl\bm z|_1
      \lesssim \|\Picurl(\hat{\bm E}-\bm E_h)\|_0.
    \end{equation}    
    Let} $\bm v = \hat{\bm E}-\bm{E}_h$, Galerkin orthogonality and the definition of $R_h$ give that for any $\bm v_h \in V_h$,
    \begin{equation}
      \begin{aligned}
        \|\Picurl(\hat{\bm E}-\bm{E}_h)\|^2_0
          &= (\hat{\bm E}-\bm{E}_h,\Picurl(\hat{\bm E}-\bm{E}_h))
        = a(\hat{\bm E}-\bm{E}_h,\bm z-R_h\bm z) \\
        &= b(\hat{\bm E}-\bm v_h, \bm z- R_h \bm z )- \Upsilon k^2\big(\Picurl(\hat{\bm E}-\bm{E}_h), e^{\rm i(\theta-\theta_*)}(\bm z- R_h \bm z)\big).
      \end{aligned}\label{eq:Picurl-error}
    \end{equation}
    {From \eqref{en:lin:projection-error}, Lemma~\ref{en:lin:approx}, and \eqref{eq:z}, it holds that
    \begin{align*}
      h^{-1} \|\Picurl(e^{\rm -i\theta_*}(\bm z-R_h\bm z))\|_0 \lesssim \|\bm z-R_h \bm z\|_{\curl,k} &\lesssim \inf_{\bm v_h \in V_h}\|\bm z- \bm v_h\|_{\Curl,k}\\
      &\lesssim kh(|\bm z|_1+k^{-1}|\Curl \bm z|_1) \\
      &\lesssim kh \|\Picurl(\hat{\bm E}-\bm E_h)\|_0.
    \end{align*}
    Hence, by \eqref{eq:Picurl-error}, the continuity of $b$, and the orthogonality, we have}
    \begin{equation*}
      \begin{aligned}
        \|\Picurl(\hat{\bm E}-\bm{E}_h)\|_0^2 & \lesssim \|\hat{\bm E}
          -\bm v_h\|_{\curl,k}\|\bm z-R_h \bm z\|_{\curl,k} + k^2\|\Picurl(\hat{\bm E}
          -\bm{E}_h)\|_0 \|\Picurl(e^{\rm -i\theta_*}(\bm z-R_h\bm z))\|_0\\
        &\lesssim kh\|\hat{\bm E}-\bm v_h\|_{\mathrm{curl},k}\|\Picurl(\hat{\bm E}-\bm{E}_h)\|_0
        +k^3h^2\|\Picurl(\hat{\bm E}-\bm{E}_h)\|_0^2 .
      \end{aligned}
    \end{equation*}
    For a sufficiently small ${C_0}$, absorbing the last term and minimizing over $\bm v_h \in V_h$, we arrive at \eqref{eq:Picurlk}.
    For any \(\boldsymbol v_h\in V_h\), by \eqref{eq:b-continue}--\eqref{eq:b-discrete} and Galerkin orthogonality, we obtain
    \begin{equation}\label{eq:error:vh-Eh}
    \begin{aligned}
        \|\boldsymbol v_h-\boldsymbol E_h\|_{\mathrm{curl},k}^2
        &\lesssim {\Rea b(\bm v_h-\bm E_h, T_h(\bm v_h-\bm E_h))}  \\
        &\lesssim |b(\boldsymbol v_h-\hat{\boldsymbol E},T_h(\boldsymbol v_h-\boldsymbol E_h))|
        +\Upsilon k^2
        |(\Pi^{\mathrm{curl}}(\hat{\boldsymbol E}-\boldsymbol E_h),
        e^{\mathrm i(\theta-\theta_*)}T_h(\boldsymbol v_h-\boldsymbol E_h))|\\
        &\lesssim\left(\|\hat{\boldsymbol E}-\boldsymbol v_h\|_{\mathrm{curl},k}
        +k\|\Pi^{\mathrm{curl}}(\hat{\boldsymbol E}-\boldsymbol E_h)\|_0\right)
        \|\boldsymbol v_h-\bm E_h\|_{\mathrm{curl},k},
    \end{aligned}
    \end{equation}
    which together with \eqref{eq:Picurlk} and triangle inequality yield \eqref{eq:error:energy}. This completes the proof.
  \end{proof}

  \begin{corollary}\label{en:lin:wellposed}
    Under the conditions of Theorem~\ref{en:fe:linear}, the FEM \eqref{en:fe:discrete}
    is well-defined and satisfies
    \begin{equation}\label{eq:discrete:stability}
      \|{\bm E}_h\|_{\curl,k} \lesssim \|\bm f\|_0.
    \end{equation}
  \end{corollary}
  \begin{proof}
    Let $\bm u \in H_0(\Curl;\Omega)$ solve $\Curl(A^{-1}\Curl\bm u) -A\bm u = \bm f \in L^2(\Omega)^3$, and set $\bm w=\hat{\bm E}-k^{-2}\bm u$. Then
    \[
      \curl(A^{-1}\curl\bm w)-k^2A\bm w
      =(1-k^{-2})(\bm f+A\bm u)
      =(1-k^{-2})\curl(A^{-1}\curl\bm u).
    \]
    By Theorem~\ref{thm:stability}, $\|\bm u\|_{\curl,1}\lesssim\|\bm f\|_0$. Since the right-hand side is divergence-free, \eqref{en:lin:weber-bound1} in Lemma \ref{en:lin:weber} implies that $\bm w \in H^1(\Omega)^3$ and $k|\bm w|_1+|\curl\bm w|_1\lesssim k\|\bm f\|_0$. Thus the approximation estimate \eqref{en:lin:interp} yields
    \[
      \inf_{\bm v_h\in V_h}\|\hat{\bm E}-\bm v_h\|_{\curl,k}
      \leq \|\bm w-\pi_h^{\curl}\bm w\|_{\curl,k}+k^{-1}\|\bm u\|_{\curl,1}
      \lesssim (kh+k^{-1})\|\bm f\|_0.
    \]
    By the triangle inequality, Theorems~\ref{thm:stability} and~\ref{en:fe:linear}, and \eqref{en:lin:mesh}, we get
    \[
      \|\bm E_h\|_{\curl,k}
      \leq \|\hat{\bm E}\|_{\curl,k}+\|\hat{\bm E}-\bm E_h\|_{\curl,k}
      \lesssim \bigl[1+(1+k^2h)(kh+k^{-1})\bigr]\|\bm f\|_0
      \lesssim \|\bm f\|_0.
    \]
    Taking $\bm f=\bm 0$ proves uniqueness, and existence follows. This completes the proof.
  \end{proof}

  {To obtain the full $L^2$ error estimate, we apply the edge element multiplier of Lemma~\ref{en:lin:super-approximation} and use an $A^*$-weighted Helmholtz decomposition of the resulting test field.}

  \begin{theorem}\label{en:lin:full-l2}
    Under the conditions of Theorem~\ref{en:fe:linear}.
    There holds
    \begin{align}
      \|\bm {\hat{E}}-\bm E_h\|_0\lesssim
      \inf_{\bm v_h\in V_h}\big(\|\hat{\bm E}-\bm v_h\|_0+
      kh\|\hat{\bm E}-\bm v_h\|_{\mathrm{curl},k}\big). \label{est:error-L2}
    \end{align}
  \end{theorem}
  \begin{proof}
    {Let $\bm e=\hat{\bm E}-\bm E_h$. For any $\bm v_h\in V_h$, denote $\bm w_h=\bm v_h-\bm E_h$ and $\bm d_h=D_h^{e^{\mi\theta_*}}\bm w_h$. Then, by \eqref{en:lin:super},
    \[
      \|\bm d_h\|_0\lesssim\|\bm w_h\|_0,\qquad
      \|\curl\bm d_h\|_0\lesssim\|\bm w_h\|_{\curl,k}, \qquad
      \|e^{\mi\theta_*}\bm w_h-\bm d_h\|_0\lesssim h\|\bm w_h\|_0.
    \]
    Let $p\in H_0^1(\Omega)$ solve
    \[
      (A^*\nabla p,\nabla q)=(A^*\bm d_h,\nabla q)\qquad\forall q\in H_0^1(\Omega).
    \]
    By Theorem~\ref{sc:wellposed}, this adjoint problem has a unique solution satisfying 
    \begin{align*}
      \|\nabla p\|_0\lesssim \|\Div(A^*\bm d_h)\|_{H^{-1}(\Omega)}\lesssim\|\bm d_h\|_0.
    \end{align*}
    Then $\bm z=\bm d_h-\nabla p\in H_0(\curl;\Omega)$ satisfies $\diver(A^*\bm z)=0$ and $\curl\bm z=\curl\bm d_h$. By \eqref{en:lin:weber-bound}, we get
    \[
      \|\bm z\|_0\lesssim\|\bm w_h\|_0,\qquad
      |\bm z|_1\lesssim\|\curl\bm d_h\|_0+\|\bm z\|_0\lesssim\|\bm w_h\|_{\curl,k}.
    \]
    Since $\bm d_h\in V_h$, Lemma~\ref{en:lin:approx}(ii) yields
    \[
      \curl(\bm d_h-\pi_h^{\curl}\bm z)=0,\qquad
      \|\bm z-\pi_h^{\curl}\bm z\|_0\lesssim h\|\bm w_h\|_{\curl,k}.
    \]
    By the definition of $G_h$ in \eqref{discrete-Helm-decomp}, $\bm d_h-\pi_h^{\curl}\bm z=\nabla\psi_h$ for some $\psi_h\in S_h$. Consequently,
    \[
      \begin{aligned}
        \|e^{\mi\theta_*}\bm e-\nabla\psi_h-\bm z\|_0
        &\leq\|\ {e^{\rm i \theta_*}}(\hat{\bm E}-\bm v_h)\|_0+\|e^{\mi\theta_*}\bm w_h-\bm d_h\|_0
          +\|\pi_h^{\curl}\bm z-\bm z\|_0
        \lesssim\|\hat{\bm E}-\bm v_h\|_0+h\|\bm w_h\|_{\curl,k}.
      \end{aligned}
    \]

    By Galerkin orthogonality, we get
    $0 = a(\hat{\bm E}-\bm E_h,\nabla \psi_h) = -k^2(A(\hat{\bm E}-\bm E_h),\nabla \psi_h)$, and moreover,
    \[
      (A\Pigrad\bm e,\bm z)=(\Pigrad\bm e,A^*\bm z)=0.
    \]
    Hence, by \eqref{eq:rotated-ellipticity} and the above equalities, it holds
    \[
      \begin{aligned}
        \|\bm e\|_0^2 \lesssim\Rea(A\bm e,e^{\mi\theta_*}\bm e) 
        &\leq |(A\bm e,e^{\mi\theta_*}\bm e-\nabla\psi_h-\bm z)|+|(A\Picurl\bm e,\bm z)|\\
        &\lesssim\|\bm e\|_0\bigl(\|\hat{\bm E}-\bm v_h\|_0+h\|\bm w_h\|_{\curl,k}\bigr)
          +\|\Picurl\bm e\|_0\|\bm w_h\|_0.
      \end{aligned}
    \]
    Using $\|\bm w_h\|_0\leq\|\bm e\|_0+\|\hat{\bm E}-\bm v_h\|_0$, Young's inequality and \eqref{eq:error:vh-Eh}, we obtain
    \begin{equation}\label{eq:weighted-l2-bound}
      \|\bm e\|_0\lesssim\|\hat{\bm E}-\bm v_h\|_0
      +h\|\hat{\bm E}-\bm v_h\|_{\curl,k}+(1+kh)\|\Picurl\bm e\|_0.
    \end{equation}
    Applying \eqref{eq:Picurlk} to \eqref{eq:weighted-l2-bound} yields \eqref{est:error-L2}. This completes the proof.}
  \end{proof}

  \begin{corollary}\label{en:fe:linear-data}
    Under the conditions of Theorem~\ref{en:fe:linear}. 
    If $\operatorname{div}\bm f=0$ in $\Omega$, then
    \[
      \|\hat{\bm E}-\bm E_h\|_{\mathrm{curl},k}\lesssim(kh+k^3h^2)\|\bm f\|_0 .
    \]
    Moreover, for the second-family EEM, we further assume that the absorbing functions are additionally piecewise \(W^{2,\infty}\) and the mesh is fitted to all interfaces of the corresponding coefficient partition, then
    \[ 
      k \|\hat{\bm E}-\bm E_h\|_{0}\lesssim
      ((kh)^2+k^3h^2)\|\bm f\|_{0} .
    \]
  \end{corollary}
  \begin{proof}
    Since $\diver\bm f=0$, using the interpolation estimate \eqref{en:lin:interp}, \eqref{en:lin:weber-bound1}, and Theorem~\ref{thm:stability}, we have
    \[
      \inf_{\bm v_h\in V_h}\|\hat{\bm E}-\bm v_h\|_{\curl,k}
      \lesssim h\bigl(k|\hat{\bm E}|_1+|\curl\hat{\bm E}|_1\bigr)
      \lesssim kh\|\bm f\|_0.
    \]
    The first assertion follows from Theorem~\ref{en:fe:linear}. 
    For the second
    assertion, by Step 4 of Section \ref{sec:pf3}, there exists a splitting $\hat{\bm E}=J\bm U + k^{-2}\nabla\phi$. Moreover, by \eqref{eq:divf-Lphi}, $\mathcal L_k^{\rm PML}\phi= 0$, and hence $\phi=0$ and $\hat{\boldsymbol E}=J\boldsymbol U$. Since $J \in W^{2,\infty}(K)$ for each $K\in\mathcal T_h$, using \eqref{mx:potential-bound} yields 
    \[
        \bigg(\sum_{K\in\mathcal T_h}
        |\hat{\boldsymbol E}|_{H^2(K)}^2\bigg)^{1/2}
        \lesssim\|\boldsymbol U\|_{H^2(\Omega)}
        \lesssim k\|\boldsymbol f\|_0.
    \]
    {Let $I_h\hat{\boldsymbol E}\in V_h^{\mathrm{II}}$ be the componentwise linear Lagrange interpolant of $\hat{\boldsymbol E}$. The standard interpolation estimate and $kh\leq1$ give}
    \[  
        \|\hat{\boldsymbol E}-I_h\hat{\boldsymbol E}\|_0
        +h\|\hat{\boldsymbol E}-I_h\hat{\boldsymbol E}\|_{\mathrm{curl},k}
        \lesssim kh^2\|\boldsymbol f\|_0.
    \]
    {The second assertion follows from Theorem \ref{en:lin:full-l2}}. Therefore we complete the proof.
  \end{proof}

  \begin{remark}
    For a divergence-free source, the first estimate in Corollary~\ref{en:fe:linear-data} consists of two terms. The $O(kh)$ term bounds the best approximation
    of the truncated UPML field in the energy norm by either family of linear edge elements.
    The second term, \(O(k^3h^2)\), bounds the pollution error and arises from the divergence-free part of the indefinite term $-k^2\Picurl(\hat{\bm E}-\bm E_h)$.
  \end{remark}

  \begin{corollary}\label{cor:error-total}
    Under the conditions of Theorem~\ref{en:fe:linear}. 
    If $\operatorname{div}\bm f=0$ in $\Omega$, then
    \[
      \|\bm E-\bm{E}_h\|_{\mathrm{curl},k,B_l}
      \lesssim 
      (kh+k^3h^2+e^{-2k\tau})\|\bm f\|_{0,B_l}.
    \]
  \end{corollary}

  \subsection{CIP-EEM}
  \label{sec:physical-cip}
  Let \(\mathcal F_h\) be the set of interior faces \(f=K^+\cap K^-\) such that \(K^+\cup K^-\subset\overline{B_l}\). For each \(f\in\mathcal F_h\), let \(h_f\) be its diameter and \(\boldsymbol n^\pm\) the outward unit normals to \(K^\pm\) on \(f\).
  As in \cite{lw26,slw26}, set 
  \[
    j_f(\boldsymbol v)=  [\Curl \bm v \times {\nu}]=(\operatorname{curl}\boldsymbol v)|_{K^+}\times\boldsymbol n^+
    +(\operatorname{curl}\boldsymbol v)|_{K^-}\times\boldsymbol n^-,
    \qquad J_\gamma(\boldsymbol u,\boldsymbol v)
    =\sum_{f\in\mathcal F_h}\gamma_f h_f\langle j_f(\boldsymbol u),j_f(\boldsymbol v)\rangle_f,
  \]
  where $\gamma_f\in\mathbb{C}$ is the penalty parameter. The CIP--EEM for \eqref{eq:weak}
  is to find $\boldsymbol E_h^\gamma\in V_h$ such that
  \begin{equation}\label{eq:CIP}
    a_{\gamma}(\bm E^{\gamma}_h,\bm v_h):=(a+J_\gamma)(\boldsymbol E_h^\gamma,\boldsymbol v_h)
    =(\boldsymbol f,\boldsymbol v_h) \quad \forall\boldsymbol v_h\in V_h.
  \end{equation}
  Let $\operatorname{curl}\boldsymbol v|_{K^\pm} \in H^1(K^\pm)^3$, write
  \[
    \|\boldsymbol v\|_{\gamma,k}^2=\|\boldsymbol v\|_{\mathrm{curl},k}^2+
    \sum_{f\in\mathcal F_h}|\gamma_f|h_f\|j_f(\boldsymbol v)\|_{0,f}^2.
  \]

  \begin{theorem}\label{thm:physical-cip}
    Under the conditions of Theorem~\ref{en:fe:linear}. There is a constant $\gamma_0>0$ such that if $|\gamma_f| \lesssim 1$ and $\Rea \gamma_f \geq -\gamma_0$,
    then the CIP--EEM \eqref{eq:CIP} admits a unique
    solution $\bm E_h^{\gamma}$. Moreover, 
    \begin{align}
      \|\hat{\bm E}-\bm E_h^\gamma \|_{\gamma,k}&\lesssim(1+k^2h)\inf_{\boldsymbol v_h\in V_h}
      \|\hat{\boldsymbol E}-\boldsymbol v_h\|_{\gamma,k}, \label{eq:physical-cip-best}\\
      \|\hat{\bm E}-\bm E_h^\gamma\|_0
      &\lesssim\inf_{\boldsymbol v_h\in V_h}
      \bigl(\|\hat{\boldsymbol E}-\boldsymbol v_h\|_0+
      kh\|\hat{\boldsymbol E}-\boldsymbol v_h\|_{\gamma,k}\bigr),
      \label{eq:physical-cip-ltwo}
    \end{align}
  \end{theorem}

  \begin{proof}
    For $\bm w_h \in V_h$, the inverse trace inequality gives
    $\sum_f h_f\|j_f(\boldsymbol w_h)\|_{0,f}^2\lesssim \|\operatorname{curl}\boldsymbol w_h\|_0^2$
    as $\operatorname{curl}\boldsymbol w_h|_K$ is piecewise constant.
    Hence $\|\bm w_h\|_{\curl,k} \eqsim \|\bm w_h\|_{\gamma,k}$.
    Define $b_\gamma=b+J_\gamma$, for $\boldsymbol u_h={\Picurl_h\boldsymbol u_h}+{\Pigrad_h\boldsymbol u_h} \in V_h$.
    For each $f\in\mathcal F_h$, as $\operatorname{curl}{\Pigrad_h\boldsymbol u_h}=0$ and
    $\theta_* = 0 $ in $B_l$, we have $j_f(T_h \bm u_h) = j_f(\bm u_h)$. Then the inverse and trace inequalities  yield
    \begin{equation}\label{eq:penality}
        \begin{aligned}
        \operatorname{Re}J_\gamma(\boldsymbol u_h,T_h \bm u_h)
        =\sum_{f\in\mathcal F_h}
        \operatorname{Re}\gamma_f\,h_f
        \|j_f(\boldsymbol u_h)\|_{0,f}^2\ge -C\gamma_0\|\operatorname{curl}\boldsymbol u_h\|_0^2.
        \end{aligned}
    \end{equation}
    Combining \eqref{est:Rebh}, \eqref{eq:penality} and taking $\gamma_0={c_1}/{(4C)}$ yield
    \begin{equation}\label{eq:bgamma}
        \operatorname{Re} b_\gamma(\boldsymbol u_h,T_h \bm u_h)
      \ge \big(\frac{c_1}{2}-C\gamma_0\big)\|\boldsymbol u_h\|_{\mathrm{curl},k}^2 \geq \frac{c_1}{4}{\|\boldsymbol u_h\|_{\Curl,k}^2}. 
    \end{equation}
    As $\operatorname{curl}\pi_h^{\mathrm{curl}}\boldsymbol v$ is piecewise constant,
     the trace inequality extends the estimate in Lemma~\ref{en:lin:approx} to
    \begin{equation}\label{eq:physical-cip-approx} 
      \|\boldsymbol v-\pi_h^{\mathrm{curl}}\boldsymbol v\|_{\gamma,k}
      \lesssim h\bigl(k|\boldsymbol v|_{H^1}+|\operatorname{curl}\boldsymbol v|_{H^1}\bigr).
    \end{equation}
    By the proof of Theorem \ref{thm:stability} and $A\in W^{1,\infty}$,
    we have \(\operatorname{curl}\hat{\boldsymbol E}\in H^1(\Omega)^3\).
    Thus $j_f(\hat{\boldsymbol E})=0$ and Galerkin orthogonality holds for $a+J_\gamma$.
    Since the auxiliary solutions $\bm u$ and $\bm z$ in the proofs of Lemma \ref{en:lin:proj}
    and Theorem \ref{en:fe:linear} have curls in \(H^1(\Omega)^3\), we obtain
    $j_f(\bm u) = j_f(\bm z) = 0$. Moreover, since
    $j_f(\nabla\psi_h)=0$, Galerkin orthogonality gives \((A\boldsymbol e,\nabla\psi_h)=0\). Therefore, using \eqref{eq:bgamma}, \eqref{eq:physical-cip-approx}, and the continuity of $b_\gamma$, we can repeat the arguments in the proofs of Lemma~\ref{en:lin:proj} and Theorems~\ref{en:fe:linear} and~\ref{en:lin:full-l2}, with $b$ replaced by $b_\gamma$ in the discrete elliptic projection and the corresponding orthogonality relations. This completes the proof.
  \end{proof}

  \begin{remark}
    If $\diver \bm f= 0$, the results in Corollary \ref{en:fe:linear-data} and Corollary \ref{cor:error-total} remain valid. 
  \end{remark}

  \section{Numerical Experiments}\label{sec:numer}

  In this section, we simulate the Maxwell problem \eqref{eq:free}, which is first truncated
  by \eqref{eq:PML} and then discretized by the EEM \eqref{en:fe:discrete} and CIP--EEM
  \eqref{eq:CIP}. All the codes are written in Firedrake \cite{rf16}. The physical domain is $B_l=(-0.15,0.15)^3$, with PML thickness $d =0.1$.
  The PML stretching is chosen as  \begin{equation}\label{eq:upml-num-profile}
    \alpha_j(x_j)=1+60\,\mathrm{i}
    \max\{|x_j|-0.15,0\},\qquad j=1,2,3.
  \end{equation}
  Then $\sigma_j(\pm L)=6$. 
  Let \(r=|x|\), \(r_0=0.045\), \(r_1=0.09\), and \(s=s(r)=(r-r_0)/(r_1-r_0)\). We set \(\chi(r)=0\) for \(r\leq r_0\) and \(\chi(r)=1\) for \(r\geq r_1\). For \(r_0<r<r_1\), we define
  \[
    \chi(r)=126s^5-420s^6+540s^7-315s^8+70s^9.
  \]
  Let $\Phi(r)={r^{-3}} h_3^{(1)}(kr)$, where $h_3^{(1)}$ denotes the spherical Hankel function of the first kind of order three. The exact solution of \eqref{eq:free} and the source term are given by
  \begin{equation}\label{eq:upml-num-field}
    \boldsymbol E=\chi\Phi (x\times\nabla(x_1x_2x_3)),\qquad
    \boldsymbol f=-\Big(\chi''\Phi+2\chi'\Phi'
    +\frac{8}{r}\chi'\Phi\Big)(x\times\nabla(x_1x_2x_3)),
  \end{equation}
  respectively, where both $\boldsymbol E$ and $\boldsymbol f$ are set to zero for $r\le r_0$.
  By construction, $\boldsymbol E $ satisfies the Silver--M\"uller radiation condition and $\boldsymbol f$ is supported in the spherical shell $r_0\le r\le r_1$
  contained in $B_l$.

  In this numerical example, we subdivide each cell of a Cartesian grid fitted to $\partial B_l $
  into six Kuhn tetrahedra. Let $\Omega_h$ be the union of the physical elements. Both families
  use the same mesh $\mathcal T_h$ . To reduce the pollution error, we adopt the CIP-EEM \eqref{eq:CIP} with penalty parameter $\gamma_f=\gamma_r+\mi \gamma_i$, where $\gamma_r=\gamma_1$ on faces parallel to a coordinate plane and $\gamma_r=\gamma_2$
  otherwise; see \cite{zw23,lw26}. 
  The penalty parameters are selected numerically for each family on meshes with $kh=1$. For the first family, we test several pairs of penalty parameters and choose the pair that minimizes the root mean square of the ratios of the relative energy-norm errors of the CIP-EEM to those of the EEM at $k=25,100,200,250$. For the second family, we start with the penalty parameters given in \cite[Eq.~(6.1)]{lw26} and adjust their real and imaginary parts using the same root-mean-square criterion at $k=250,350$, with the CIP-EEM errors obtained using the original penalty parameters as the reference. The small negative imaginary parts are introduced to enhance stability, motivated by the absolute stability result in \cite{lw26}. The resulting penalty parameters are fixed throughout the numerical experiments. We set
  \begin{equation}\label{eq:upml-num-gamma}
    (\gamma_1,\gamma_2)=
    \begin{cases}
      (-0.0225,\,0.005),
      &\text{for the first family},\\[2pt]
      \big(-\tfrac{\sqrt{2}}{24},\,
      -\tfrac{\sqrt{6}}{72}\big),
      &\text{for the second family},
    \end{cases}
    \qquad
    \gamma_i = -0.003.
  \end{equation}

  \begin{figure}[thbp]
    \centering
    \includegraphics[width=\textwidth,
        trim=0 5bp 0 0,clip]{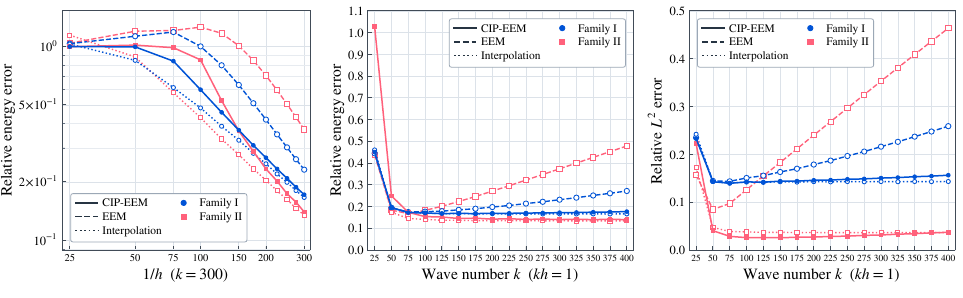}
    \par\vspace{-10pt}
    \caption{Relative energy-errors for $k=300$ (left) and $kh=1$ (middle), and relative $L^2$-errors for $kh=1$ (right).}
    \label{fig:upml-eem-h}
    \label{fig:upml-eem-kh}
    \vspace{-6pt}
  \end{figure}
  
  Figure~\ref{fig:upml-eem-kh} compares the relative energy-errors for fixed $k$ (left),
  at fixed resolution $kh=1$ (middle) and relative $L^2$-norm errors (right) at $kh=1$.
  It can be observed that, for \(k=300\) (left), the relative energy errors of both methods
  gradually approach the corresponding interpolation errors and exhibit first-order convergence
  as the mesh is refined. For fixed \(kh=1\) (middle and right), the interpolation errors
  remain nearly constant as \(k\) increases from $100$ to $400$, whereas the EEM errors increase
  in both norms. The widening gap indicates a pollution effect, which is more pronounced
  for the second family despite its smaller interpolation errors. The CIP-EEM substantially
  reduces the pollution error for both families at large wavenumbers.

  \par\medskip
  \noindent\textbf{Declaration on AI use.}\enspace
  LLMs were used to proofread the entire manuscript and improve the clarity of the English exposition. All mathematical statements, proofs, references, and computational results were independently checked by the authors, who take full responsibility for the content.

  \bibliographystyle{siam}
  \bibliography{maxwell_upml_linear}
\end{document}